\documentclass[12pt,a4paper]{amsart}
\usepackage[T1]{fontenc}
\usepackage[utf8]{inputenc}
\usepackage{lmodern}
\usepackage{amsmath,amssymb,amsthm,mathtools}
\usepackage[a4paper,margin=2.6cm]{geometry}
\usepackage{microtype}
\usepackage{tikz}
\definecolor{neucol}{RGB}{31,94,166}
\definecolor{dircol}{RGB}{196,30,58}
\definecolor{capcol}{RGB}{214,122,22}
\definecolor{inncol}{RGB}{16,140,110}
\usepackage[colorlinks=true,linkcolor=black,citecolor=black,urlcolor=black]{hyperref}

\newtheorem{theorem}{Theorem}[section]
\newtheorem{proposition}[theorem]{Proposition}
\newtheorem{lemma}[theorem]{Lemma}
\newtheorem{corollary}[theorem]{Corollary}
\theoremstyle{definition}

\theoremstyle{remark}
\newtheorem{remark}[theorem]{Remark}

\newcommand{\R}{\mathbb R}
\newcommand{\Per}{P}
\newcommand{\Hh}{\mathcal H}
\newcommand{\G}{\mathcal G}
\newcommand{\J}{\mathcal J}
\newcommand{\Lam}{\Lambda_{n,p}}
\newcommand{\norm}[2]{\left\lVert #1\right\rVert_{L^{#2}(\Omega)}}

\begin{document}

\title[Sharpness of lower  bound for Neumann eigenvalues]
{Sharpness of a lower bound for the first nonzero Neumann
eigenvalue of the $p$-Laplacian}

\author{Barbara Brandolini}
\address{Dipartimento di Matematica e Informatica, Universit\`a degli
Studi di Palermo, via Archirafi 34, 90123 Palermo, Italy}
\email{barbara.brandolini@unipa.it}

\author{Francesco Chiacchio}
\address{Dipartimento di Matematica e Applicazioni ``Renato
Caccioppoli'', Universit\`a degli Studi di Napoli Federico II, Via Cintia,
Complesso Universitario Monte S. Angelo, 80143 Napoli, Italy}
\email{francesco.chiacchio@unina.it}

\author{Cristina Trombetti}
\address{Dipartimento di Matematica e Applicazioni ``Renato
Caccioppoli'', Universit\`a degli Studi di Napoli Federico II, Via Cintia,
Complesso Universitario Monte S. Angelo, 80143 Napoli, Italy}
\email{cristina.trombetti@unina.it}


\begin{abstract}
In our previous paper \cite{BCT} we proved that, for every bounded Lipschitz domain $\Omega\subset\R^n$, $n\ge2$, the
first nonzero eigenvalue $\mu_{1,p}(\Omega)$ of the $p$-Laplacian with homogeneous Neumann boundary conditions satisfies
\[
 \mu_{1,p}(\Omega)\ge\frac{2^{p/n}\Lambda_{n,p}}{n^p}\,
 \frac{K_n(\Omega)^p}{|\Omega|^{p/n}},
\]
where $K_n(\Omega)$ is the relative isoperimetric constant of $\Omega$
and $\Lambda_{n,p}$ is the first Dirichlet eigenvalue of the
$p$-Laplacian in the unit ball. Here, we show that the above estimate is sharp for every $n\ge2$ and every $p>1$, partially correcting a stronger bound stated by Aviny\'o in \cite{Avinyo}.
The optimality is shown along the family of thin double cones obtained
by rotating a rhombus, with opening angle $\beta$, about its longer diagonal. The key geometric
result is the first-order asymptotics of the relative isoperimetric
constant of these sets, obtained by an anisotropic compactness argument
and an weighted isoperimetric inequality on an interval; the
optimal bisections are shown to converge to half-cones. On the spectral side we show, for every $p>1$, that the
first nonzero Neumann eigenvalue of the double cones is asymptotic to
the first eigenvalue of a mixed problem on a half-cone, with Dirichlet
condition on the flat equatorial cut, and that both converge to
$\Lambda_{n,p}$; the lower bound is provided by the inequality itself,
so that no information on the eigenfunctions is needed. For the
Laplacian, a parity decomposition shows that, for thin cones, the first
eigenvalue is simple, lies between $j_{n/2-1,1}^2$ and
$j_{n/2-1,1}^2/\cos^2(\beta/2)$, and its eigenfunction is odd with nodal
set the equatorial section. 
\end{abstract}

\maketitle

\section{Introduction}
\label{sec:intro}

Let $\Omega\subset\R^n$, $n\ge2$, be a bounded domain with Lipschitz
boundary, and let $p>1$. We denote by $\mu_{1,p}(\Omega)$ the first
nonzero eigenvalue of the $p$-Laplacian with homogeneous Neumann
boundary conditions,
\[
 -\operatorname{div}\bigl(|\nabla u|^{p-2}\nabla u\bigr)=\mu\,|u|^{p-2}u
 \quad\text{in }\Omega,
 \qquad
 |\nabla u|^{p-2}\partial_\nu u=0\quad\text{on }\partial\Omega .
\]
In contrast with the Dirichlet problem, the volume of $\Omega$ alone
 does not give a lower bound for $\mu_{1,p}(\Omega)$: a domain can become thinner
and thinner or develop a narrow bottleneck, while keeping its volume
fixed, and its first nonzero Neumann eigenvalue then tends to zero. This
is consistent with the Szeg\H{o}--Weinberger inequality \cite{Weinberger},
which, for $p=2$, is an \emph{upper} bound for the first nonzero Neumann
eigenvalue in terms of volume. A lower bound must therefore contain
some geometric information that can detect thinness and internal
separation. For convex domains and $p=2$ the classical example is the
Payne--Weinberger inequality $\mu_{1,2}(\Omega)\ge\pi^2/d(\Omega)^2$
\cite{PayneWeinberger}, in terms of diameter $d(\Omega)$.

For general domains, a natural quantity is the relative isoperimetric
constant
\[
 K_n(\Omega)=\inf_{0<|E|<|\Omega|}
 \frac{\Per_\Omega(E)}{\min\{|E|,|\Omega\setminus E|\}^{(n-1)/n}},
\]
where $\Per_\Omega(E)$ is the perimeter of $E$ relative to $\Omega$. It
measures the least area needed to divide $\Omega$ into two parts, with
the scale-invariant normalization of the isoperimetric inequality.
Relative isoperimetric inequalities enter naturally in rearrangement
arguments for Neumann eigenfunctions: since a first eigenfunction
changes sign, one may symmetrize separately its positive and negative
parts, one of which is supported in a set of measure at most
$|\Omega|/2$. In \cite[Theorem~1.1]{BCT} we followed this strategy and
proved that, for every bounded Lipschitz domain and every $p>1$,
\begin{equation}\label{eq:BCT-intro}
 \mu_{1,p}(\Omega)\ge C_{\mathrm{BCT}}(n,p)\,
 \frac{K_n(\Omega)^p}{|\Omega|^{p/n}},
 \qquad
 C_{\mathrm{BCT}}(n,p)=\frac{2^{p/n}\Lam}{n^p},
\end{equation}
where $\Lam$ is the first Dirichlet eigenvalue of the $p$-Laplacian in
the unit ball of $\R^n$; for $p=2$, $\Lambda_{n,2}=j_{n/2-1,1}^2$, where
$j_{\nu,1}$ is the first positive zero of the Bessel function $J_\nu$.
The factor $2^{p/n}$ records precisely the fact that the nodal domain
used in the symmetrization procedure has at most half the volume of $\Omega$.

The question we address in this paper is whether the constant
$C_{\mathrm{BCT}}(n,p)$ in \eqref{eq:BCT-intro} can be improved. Our main
result is that it cannot.

\begin{theorem}\label{thm:main}
For every $n\ge2$ and every $p>1$,
\[
 \inf\Bigl\{\frac{\mu_{1,p}(\Omega)\,|\Omega|^{p/n}}{K_n(\Omega)^p}:\
 \Omega\subset\R^n\ \text{bounded Lipschitz domain}\Bigr\}
 =C_{\mathrm{BCT}}(n,p).
\]
More precisely, if $\G_\beta^{(n)}$ is the double cone obtained by
rotating the rhombus with unit side and acute angle $\beta$ about its
longer diagonal (see \eqref{eq:rombo-ruotato} below), then
\[
 \lim_{\beta\downarrow0}
 \frac{\mu_{1,p}(\G_\beta^{(n)})\,|\G_\beta^{(n)}|^{p/n}}
 {K_n(\G_\beta^{(n)})^p}=C_{\mathrm{BCT}}(n,p).
\]
\end{theorem}

Since the double cones $\G_\beta^{(n)}$ are convex, the infimum is
already approached within the class of convex sets. In \cite{BCT} the
optimality was established for $n=p=2$ by means of planar rhombi,
combining Cianchi's explicit formula for the relative isoperimetric
constant of centrally symmetric planar convex sets \cite{Cianchi} with
the identification of the nodal line of the first eigenfunction of the
rhombus \cite{BCT09}. In higher dimension neither ingredient is
available. On the geometric side, there is no explicit formula for $K_n$
of the natural extremal candidates, and the problem becomes a genuinely
$n$-dimensional isoperimetric question. On the spectral side, one needs
to control the first eigenvalue of the candidates, and for $p\ne2$ no
nodal information is available.

\begin{figure}[t]
\centering
\begin{tikzpicture}[line cap=round,line join=round,font=\footnotesize]
\pgfmathsetmacro{\th}{20}
\pgfmathsetmacro{\a}{cos(\th)}
\pgfmathsetmacro{\b}{sin(\th)}
\begin{scope}[scale=2.0]
 \fill[capcol!5] (\a,0) circle (1);
 \draw[capcol,dashed] (\a,0) circle (1);
 \draw[gray!60] (-1.05,0) -- (2.05,0);
 \fill[gray!18] (-\a,0) -- (0,\b) -- (0,-\b) -- cycle;
 \draw[gray!70] (0,\b) -- (-\a,0) -- (0,-\b);
 \fill[neucol!14] (0,\b) -- (\a,0) -- (0,-\b) -- cycle;
 \draw[capcol,thick] (0,\b) arc[start angle=180-\th,end angle=180+\th,radius=1];
 \draw[neucol,very thick] (0,\b) -- (\a,0) -- (0,-\b);
 \draw[dircol,very thick] (0,-\b) -- (0,\b);
 \draw[thin] (\a,0) ++(180-\th:0.3) arc[start angle=180-\th,end angle=180+\th,radius=0.3];
 \node[fill=neucol!14,inner sep=0.5pt] at (\a-0.42,0) {$\beta$};
 \fill (\a,0) circle (0.9pt);
 \node[below right] at (\a,0) {$V$};
 \node[neucol,above right] at (0.5*\a,0.5*\b) {$N$};
 \node[neucol,below right] at (0.5*\a,-0.5*\b) {$N$};
 \node at (0.26,0.07) {$C_\beta$};
 \node[dircol] at (-0.1,-0.13) {$D$};
 \draw[dircol,thin] (0,0.2) -- (-0.22,0.55) node[above] {$\Sigma_\beta$};
 \node[capcol] at (\a+0.86,0.86) {$\partial B_1(V)$};
 \node at (0.45,1.35) {\small (a) Meridian section};
\end{scope}
\begin{scope}[shift={(8.3cm,0)},xscale=22,yscale=6.3]
 \pgfmathsetmacro{\xm}{0.14}
 \pgfmathsetmacro{\ym}{\b*(1-\xm/\a)}
 \fill[neucol!14] (0,\b) -- (\xm,\ym) -- (\xm,-\ym) -- (0,-\b) -- cycle;
 \fill[capcol!20] plot[domain=-\th:\th,samples=40] ({\a-cos(\x)},{sin(\x)}) -- cycle;
 \fill[inncol!18] (0,-\b) -- plot[domain=-\th:\th,samples=40] ({\a*(1-cos(\x))},{\a*sin(\x)}) -- (0,\b) -- cycle;
 \draw[gray!60] (-0.075,0) -- (0.09,0);
 \draw[gray!70,->] (0.09,0) -- (\xm,0) node[right,black] {towards $V$};
 \draw[capcol,thick] plot[domain=-\th:\th,samples=40] ({\a-cos(\x)},{sin(\x)});
 \draw[inncol,thick] plot[domain=-\th:\th,samples=40] ({\a*(1-cos(\x))},{\a*sin(\x)});
 \draw[dircol,very thick] (0,-\b) -- (0,\b);
 \draw[neucol,very thick] (0,\b) -- (\xm,\ym);
 \draw[neucol,very thick] (0,-\b) -- (\xm,-\ym);
 \node[neucol,above] at (0.1,{\b*(1-0.1/\a)}) {$N$};
 \node[neucol,below] at (0.1,{-\b*(1-0.1/\a)}) {$N$};
 \node[dircol] at (-0.026,-0.07) {$D$};
 \draw[thin] (0,0.16) -- (-0.075,0.24) node[left,align=right,dircol] {flat cut $\Sigma_\beta$};
 \draw[thin] ({\a-cos(7)},{-sin(7)}) -- (-0.075,-0.22) node[left,align=right,capcol] {outer cap\\ $r=1$};
 \draw[thin] ({\a*(1-cos(12))},{\a*sin(12)}) -- (0.1,0.12) node[right,align=left,inncol] {inner cap\\ $r=a_\beta$};
 \node at (0.035,{\b+0.085}) {\small (b) Enlarged view of the cuts};
 \node at (0.035,{-\b-0.13}) {$a_\beta\le\varrho(\varphi)=\dfrac{a_\beta}{\cos\varphi}\le1$};
\end{scope}
\end{tikzpicture}
\caption{(a) Meridian section of the double cone $\G_\beta^{(n)}$ through
its axis. The half-cone $C_\beta$ carries the Neumann condition ($N$) on
its lateral boundary and the Dirichlet condition ($D$) on the flat
equatorial cut $\Sigma_\beta$; the other half-cone is shown in grey, and
the dashed circle is the boundary of the ball of radius $1$ centred at
the vertex $V=a_\beta e_1$, $a_\beta=\cos(\beta/2)$. (b) Enlarged view
near $\Sigma_\beta$, with the horizontal scale exaggerated. In polar
coordinates $(r,\varphi)$ centred at $V$, with $\varphi\in[0,\beta/2]$
the angle from the axis, the flat cut is $\{r=\varrho(\varphi)\}$, so that
it lies between the inner cap $\{r=a_\beta\}$ and the outer cap
$\{r=1\}$; both caps collapse onto $\Sigma_\beta$ as $\beta\to0$.}
\label{fig:cone}
\end{figure}
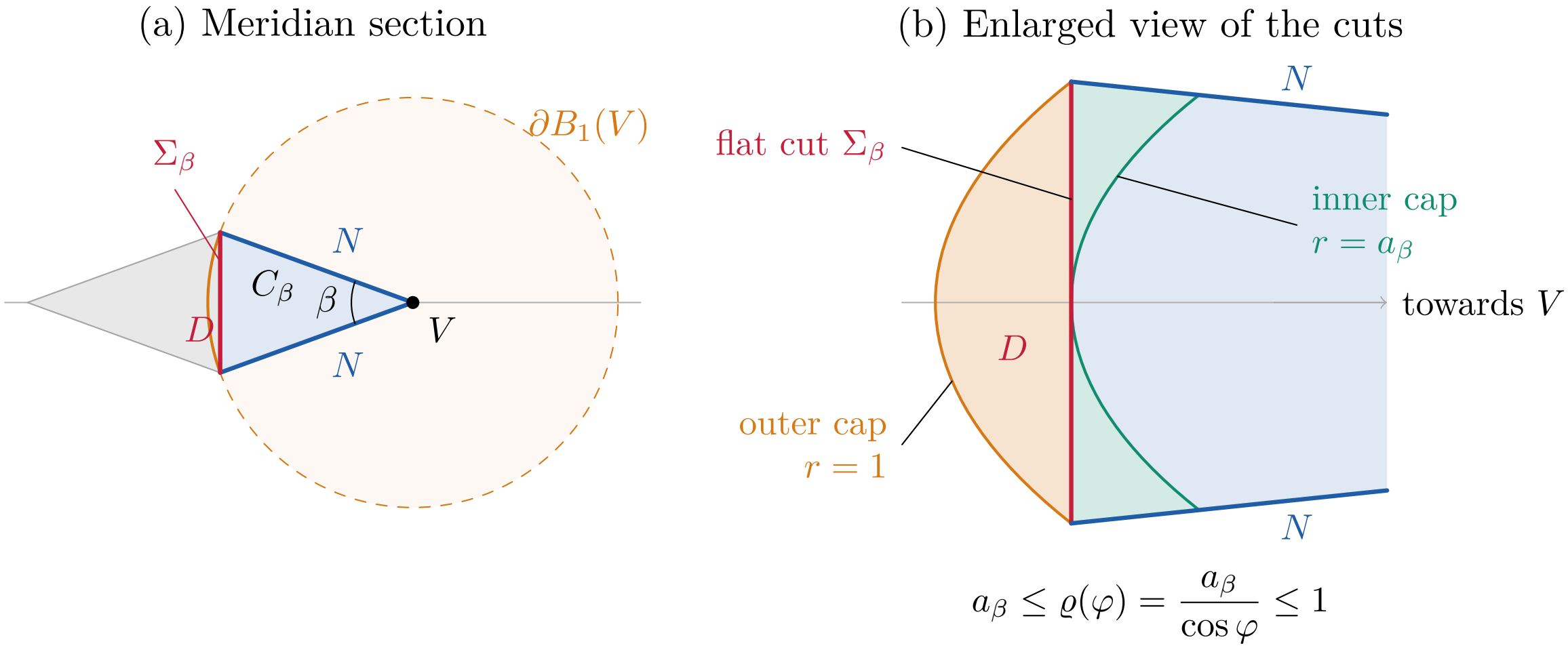

The candidates are the rotational double cones $\G_\beta^{(n)}$: every
meridian section through the axis is the original rhombus, and every
section orthogonal to the axis is a ball of $\R^{n-1}$. As $\beta\to0$
they retain the two features that drive the planar construction: their
transverse size tends to zero, while their generators keep unit length.
The reason for this choice is illustrated in Figure~\ref{fig:cone}. In
the symmetrization argument behind \eqref{eq:BCT-intro}, the level sets
of a first eigenfunction inside a nodal domain are compared, by means of
the relative isoperimetric inequality, with balls. Equality would require the nodal set to be an optimal bisection of $\Omega$, and the level sets of the eigenfunction to be relative isoperimetric sets in each nodal domain. Thin double cones realize both
requirements asymptotically. Let
\[
 C_\beta=\G_\beta^{(n)}\cap\{x>0\},\qquad
 \Sigma_\beta=\G_\beta^{(n)}\cap\{x=0\}
\]
be one of the two half-cones, with vertex $V=\cos(\beta/2)e_1$, and the
flat equatorial cut, respectively, and let $\lambda^{DN}_p(C_\beta)$ be
the first eigenvalue of the $p$-Laplacian in $C_\beta$ with Dirichlet
condition on $\Sigma_\beta$ and Neumann condition on the lateral
boundary. By symmetry, it is natural to expect that for small $\beta$
the nodal set of a first eigenfunction of $\G_\beta^{(n)}$ is
$\Sigma_\beta$, and in this case
$\mu_{1,p}(\G_\beta^{(n)})=\lambda^{DN}_p(C_\beta)$. In polar coordinates
centred at $V$, the flat cut lies between two spherical caps, of radii
$\cos(\beta/2)$ and $1$ (Figure~\ref{fig:cone}(b)). On a spherical
sector with vertex $V$, with Dirichlet condition on a cap of radius $R$
and Neumann condition on the lateral boundary, the first eigenvalue is
$\Lam R^{-p}$, the Dirichlet eigenvalue of the ball of radius $R$, and
it is attained by a radial function: the lateral boundary is made of
rays through $V$, so that radial functions automatically satisfy the
Neumann condition there. As $\beta\to0$ both caps collapse onto the flat
cut, and $\lambda^{DN}_p(C_\beta)\to\Lam$. The level sets of the radial
eigenfunction are smaller sectors at the vertex, and these sectors are
asymptotically optimal for the relative isoperimetric problem in
$\G_\beta^{(n)}$, as is the flat cut for the bisection problem
(Theorem~\ref{thm:K} below and Corollary~\ref{cor:equator-not-optimal}).
In this sense, in the limit each half of the double cone behaves, with
respect to both problems, like a ball, and the two halves are glued
along the nodal set; the factor $2^{p/n}$ in \eqref{eq:BCT-intro}
accounts for the fact that each of them carries half of the volume.

Turning this heuristic into a proof requires a geometric and a spectral
result. The geometric one determines the leading term of the relative
isoperimetric constant of the double cones.

\begin{theorem}
\label{thm:K}
For every $n\ge2$,
\[
 K_n(\G_\beta^{(n)})
 =n^{\frac{n-1}n}\omega_{n-1}^{\frac1n}\tan^{\frac{n-1}n}
 \Bigl(\frac\beta2\Bigr)\,\bigl(1+o(1)\bigr),
 \qquad\beta\downarrow0,
\]
where $\omega_{n-1}$ is the volume of the unit ball of $\R^{n-1}$.
Moreover, the optimal bisections of $\G_\beta^{(n)}$, rescaled to a
fixed double cone, converge, up to subsequences and up to the reflection $x\mapsto -x$, to a half-cone.
\end{theorem}

The right-hand side is the value given by the flat equatorial cut, which
supplies at once the upper bound. The equatorial cut, however, is never
optimal: for every $\beta$ it is beaten by small spherical sectors at the
vertices (Corollary~\ref{cor:equator-not-optimal}). The lower bound is
therefore the heart of the matter, and it is obtained through a singular
limit. The concavity of the relative isoperimetric profile of convex
bodies \cite{Kuwert,RV} reduces the computation of $K_n$ to a bisection
problem. Mapping all the double cones onto a fixed one by an anisotropic
dilation, the relative perimeter becomes an anisotropic perimeter in
which interfaces with transverse normal cost a factor $\cot(\beta/2)$,
which tends to infinity. A compactness argument in $BV$ then shows that
rescaled optimal bisections converge to \emph{cylinders}, that is, to
unions of full transverse sections over a set of locally finite
perimeter on the axis. The limit problem is a weighted isoperimetric
inequality on the interval $(-1,1)$, with weight
$w(t)=\omega_{n-1}(1-|t|)^{n-1}$ given by the measure of the sections. We
prove it by an elementary argument based on the identity
$w=k\,g^{(n-1)/n}$, where $g(t)$ is the volume of the tip of the cone
beyond the section at height $t$, and on the subadditivity of
$s\mapsto s^{(n-1)/n}$ (Lemma~\ref{lem:pesato}). Its only minimizers are
the two half-intervals, which yields both the constant in
Theorem~\ref{thm:K} and the shape of the limit bisections. This scheme
is the geometric counterpart of the spectral argument in the proof of
\cite[Theorem~3.1]{BNT}, where an anisotropic rescaling of the same kind
reduces the eigenvalue problem on thin double cones to a one-dimensional
problem with the same weight: the role played there by
\cite[Lemma~A.1]{BNT}, which locates the sign change of one-dimensional
minimizers at the midpoint, is played here by Lemma~\ref{lem:pesato},
which shows that the optimal cut is at the midpoint.

The spectral counterpart is the following.

\begin{theorem}
\label{thm:mu}
For every $n\ge2$, $p>1$ and $\beta\in(0,\pi/2)$,
\begin{equation}\label{eq:thm-mu}
 \Lam\le\lambda^{DN}_p(C_\beta)\le\frac{\Lam}{\cos^p(\beta/2)}
 \qquad\text{and}\qquad
 \mu_{1,p}(\G_\beta^{(n)})\le\lambda^{DN}_p(C_\beta).
\end{equation}
Moreover,
\[
 \lim_{\beta\downarrow0}\mu_{1,p}(\G_\beta^{(n)})
 =\lim_{\beta\downarrow0}\lambda^{DN}_p(C_\beta)=\Lam .
\]
\end{theorem}

The inequalities in \eqref{eq:thm-mu} make the comparison with the two
caps rigorous, for every $p>1$. The first two follow from the inclusion
of $C_\beta$ between the spherical sectors bounded by the inner and the
outer cap, and from the fact that the mixed problem on such a sector has
the same first eigenvalue as the ball. The third one
follows by odd reflection across $\Sigma_\beta$. Applied to the radial
eigenfunction of the inner sector, the odd reflection produces an
explicit test function: the first Dirichlet eigenfunction of the ball of
radius $\cos(\beta/2)$ centred at one vertex, minus its mirror image
centred at the other vertex.

What \eqref{eq:thm-mu} does not give is a lower bound for
$\mu_{1,p}(\G_\beta^{(n)})$. An upper bound for an eigenvalue only
requires a test function, whereas a lower bound requires control of all
competitors, or some information on the first eigenfunction, such as its
symmetry or its nodal set. For $p\ne2$ such information is not
available: the $p$-Laplacian is not linear, the odd and even parts of an
eigenfunction are not eigenfunctions, and we do not know whether a first
eigenfunction of $\G_\beta^{(n)}$ is odd, nor whether its nodal set is
$\Sigma_\beta$. We circumvent the difficulty by means of
\eqref{eq:BCT-intro} itself: combined with Theorem~\ref{thm:K}, it gives
$\mu_{1,p}(\G_\beta^{(n)})\ge\Lam(1+o(1))$. In other words, the
inequality whose sharpness we want to prove provides the half of the
spectral asymptotics which is difficult to obtain directly, and no
information on the first eigenfunction is needed. As a consequence,
$\mu_{1,p}(\G_\beta^{(n)})$ and $\lambda^{DN}_p(C_\beta)$ are
asymptotically equal for every $p>1$, which is the eigenvalue version of
the heuristic described above. Theorem~\ref{thm:main} then follows at
once, because the right-hand side of \eqref{eq:BCT-intro} computed on
$\G_\beta^{(n)}$ and the eigenvalue $\mu_{1,p}(\G_\beta^{(n)})$ have the
same limit $\Lam$.

We recall that thin double cones also play a central role in the work \cite{BNT} by Brasco,
Nitsch and Trombetti  on the Szeg\H{o}--Weinberger problem for
the $p$-Laplacian, and it is worth making precise the relation between
the two papers. In \cite[Theorem~3.1]{BNT} it is proved that every
bounded convex set $\Omega\subset\R^n$ satisfies
\begin{equation}\label{eq:BNT}
 \mu_{1,p}(\Omega)<\frac{2^p\Lam}{\operatorname{diam}(\Omega)^p},
\end{equation}
and that \eqref{eq:BNT} is sharp: along double cones of fixed diameter
collapsing onto a segment, which up to homotheties are our sets
$\G_\beta^{(n)}$, the first nonzero Neumann eigenvalue converges to the
right-hand side \cite[formula~(3.2)]{BNT}. The same family is thus
extremal for two estimates of opposite nature: the upper bound
\eqref{eq:BNT} in terms of the diameter, valid for convex sets, and the
lower bound \eqref{eq:BCT-intro} in terms of the volume and of the
relative isoperimetric constant, valid for all Lipschitz domains. Since
$\operatorname{diam}(\G_\beta^{(n)})=2\cos(\beta/2)$, inequality
\eqref{eq:BNT} applied to $\G_\beta^{(n)}$ gives, in strict form, the
upper bound $\mu_{1,p}(\G_\beta^{(n)})\le\Lam/\cos^p(\beta/2)$ contained
in \eqref{eq:thm-mu}, and the sharpness statement of \cite{BNT} gives
the limit in Theorem~\ref{thm:mu}.

Our proofs, however, are different and use no results from \cite{BNT}, even in the convex case. For
a general convex set, the upper bound \eqref{eq:BNT} is obtained in
\cite{BNT} with two caps of radius $\operatorname{diam}(\Omega)/2$
centred at two diametral points, by an integration by parts which uses
convexity. For $\G_\beta^{(n)}$ the caps are centred at the vertices and
the test function coincides with ours (Remark~\ref{rem:two-cap}), but we
derive the estimate from the comparison of the mixed problem with
spherical sectors. The lower bound for the Neumann
eigenvalue is proved in \cite{BNT} directly: after an anisotropic
rescaling, minimizers converge to a function of the axial variable which
minimizes a one-dimensional weighted Neumann problem, and a genuinely
nonlinear analysis of this problem \cite[Lemma~A.1]{BNT} shows that its
minimizers vanish only at the midpoint, so that they solve the radial
Dirichlet problem in a ball. In particular, the proof of
\cite[Theorem~3.1]{BNT} shows that, for every $p>1$, suitably rescaled
first eigenfunctions of thin double cones converge, up to subsequences,
to a function of the axial variable which vanishes only on the
equatorial section; this is the asymptotic counterpart of the heuristic
of Figure~\ref{fig:cone}. We do not need this analysis, since in our
approach the lower bound for $\mu_{1,p}(\G_\beta^{(n)})$ follows from
\eqref{eq:BCT-intro} and Theorem~\ref{thm:K}. Finally, combining
\eqref{eq:BCT-intro} with \eqref{eq:BNT} yields a purely geometric
inequality for convex sets, asymptotically sharp on $\G_\beta^{(n)}$
(Remark~\ref{rem:geometric}); this is the only point of the paper where
a result of \cite{BNT} is used, and it plays no role in the proofs of
our main outcomes.

For the Laplacian, linearity makes a direct analysis possible, and the
heuristic of Figure~\ref{fig:cone} can be fully justified, independently
of \eqref{eq:BCT-intro}, of Theorem~\ref{thm:K} and of \cite{BNT}.
Reflection across the equatorial hyperplane splits the Neumann spectrum
of $\G_\beta^{(n)}$ into an odd and an even part. The lowest odd
eigenvalue is precisely $\lambda^{DN}_2(C_\beta)$, which is controlled by
\eqref{eq:thm-mu}; for $n=2$ this is the sector comparison used in
\cite{BCT} for the rhombus. The lowest nonzero even eigenvalue, on the contrary, which is the first
nonzero Neumann eigenvalue of $C_\beta$, converges to
$j_{n/2,1}^2>j_{n/2-1,1}^2$, so that the even branch is eventually
separated from the odd one. This replaces, in every
dimension, the nodal-line result of \cite{BCT09}.

\begin{theorem}\label{thm:linear}
Let $p=2$ and $n\ge2$. There exists $\beta_0=\beta_0(n)>0$ such that,
for $0<\beta<\beta_0$, the first nonzero Neumann eigenvalue of
$\G_\beta^{(n)}$ is simple, $\mu_{1,2}(\G_\beta^{(n)})=\lambda^{DN}_2(C_\beta)$,
and
\[
 j_{n/2-1,1}^2\le\mu_{1,2}(\G_\beta^{(n)})\le
 \frac{j_{n/2-1,1}^2}{\cos^2(\beta/2)} .
\]
Every first eigenfunction is odd with respect to the equatorial
hyperplane, and its nodal set is the equatorial section of
$\G_\beta^{(n)}$. In particular $\mu_{1,2}(\G_\beta^{(n)})\to j_{n/2-1,1}^2$.
\end{theorem}

It remains to discuss a stronger estimate that appears in the
literature, and which would make Theorem~\ref{thm:main} false. In
\cite[Theorem~3.4]{Avinyo} Aviny\'o states, for every $p>1$, an estimate
of the same form as \eqref{eq:BCT-intro}, with constant
$C_{\mathrm A}(n,p)=2^{p/n}\bigl(n/(p(n-1))\bigr)^p$; this estimate is
also recalled in \cite[Section~3.2]{BCT}. Since $\Lambda_{n,p}\to n$ as
$p\downarrow1$ \cite{KawohlFridman}, the ratio
$C_{\mathrm A}(n,p)/C_{\mathrm{BCT}}(n,p)$ tends to $n/(n-1)>1$. Thus, if
Aviny\'o's estimate were true for $p$ close to $1$, it would strictly
improve \eqref{eq:BCT-intro}, and our constant could not be optimal.
Clarifying this point is therefore a necessary part of our analysis, and
it is the content of Section~\ref{sec:avinyo}. We first show that
Aviny\'o's estimate fails in part of its claimed range by means of an
explicit counterexample;
We then locate the incorrect step of the
proof, 
and we obtain a
corrected statement valid for every $p>1$, which coincides with
Aviny\'o's estimate for $p\ge n/(n-1)$ and whose constant, consistently
with Theorem~\ref{thm:main}, never exceeds $C_{\mathrm{BCT}}(n,p)$. Since
$2\ge n/(n-1)$ for every $n\ge2$, we explicitly observe that the linear result by Aviny\'o and Mora
\cite{AvinyoMora} is not affected.

The paper is organized as follows. In Section~\ref{sec:prelim} we fix
the notation and we recall the facts on the
relative isoperimetric profile of convex sets that reduce our problem to
bisections. Section~\ref{sec:avinyo} is devoted to Aviny\'o's
estimate, while in Section~\ref{sec:rombi} we introduce the double cones, compare two explicit competitors and discuss the change of variables and the
anisotropic perimeter. The proof of Theorem~\ref{thm:K}
occupies Section~\ref{sec:proof-K}. In Section~\ref{sec:proof-main} we
study the mixed problems on half-cones and spherical sectors and prove
Theorems~\ref{thm:mu} and~\ref{thm:main}. Finally,
Theorem~\ref{thm:linear} is proved in Section~\ref{sec:linear}.

\section{Notation and preliminaries}
\label{sec:prelim}

Throughout the paper, $n\ge2$, $p>1$. We denote by $B_r^k$ the ball of radius $r$ centred at the origin of
$\R^k$, by $B_r^k(y)$ the ball of radius $r$ centred at $y$ in $\R^k$, by
$\omega_k=|B_1^k|$, and by $\lambda_{1,p}$ the first Dirichlet eigenvalue
of the $p$-Laplacian. We set $\Lam=\lambda_{1,p}(B_1^n)$, so that
$\lambda_{1,p}(B^n_R)=\Lam R^{-p}$, and $\Lambda_{n,2}=j_{n/2-1,1}^2$.  If $\Omega\subset\R^n$ is a bounded connected
domain with Lipschitz boundary, the first nonzero Neumann eigenvalue of
the $p$-Laplacian is characterized by
\begin{equation}\label{eq:rayleigh}
 \mu_{1,p}(\Omega)=
 \min\Bigl\{\frac{\int_\Omega|\nabla u|^p\,dx}{\int_\Omega|u|^p\,dx}:\
 u\in W^{1,p}(\Omega)\setminus\{0\},\
 \int_\Omega|u|^{p-2}u\, dx=0\Bigr\}.
\end{equation}
We write $|E|$
for the Lebesgue measure of $E$ and $\Per_\Omega(E)$
for the perimeter of $E$ relative to $\Omega$. For $1\le\alpha\le n/(n-1)$
we set
\begin{equation}\label{eq:gamma}
 \gamma_\alpha(\Omega)=
 \inf\Bigl\{\frac{\Per_\Omega(E)}{|E|^{1/\alpha}}:\ E\subset\Omega\
 \text{measurable},\ 0<|E|\le|\Omega|/2\Bigr\}.
\end{equation}
The relative isoperimetric constant of $\Omega$ is
\begin{equation}\label{eq:K}
 K_n(\Omega)
 =\inf_{0<|E|<|\Omega|}
 \frac{\Per_\Omega(E)}{\min\{|E|,|\Omega\setminus E|\}^{(n-1)/n}}
 =\gamma_{n/(n-1)}(\Omega),
\end{equation}
where the second equality follows by replacing, if necessary, $E$ with
$\Omega\setminus E$, which has the same perimeter relative to $\Omega$ as $E$.

For a bounded domain $\Omega\subset\R^n$, the \emph{relative
isoperimetric profile} is defined as
\begin{equation*}\label{eq:profilo}
 I_\Omega(t)=\inf\bigl\{\Per_\Omega(E):\ E\subset\Omega\ \text{measurable},
 \ |E|=t\bigr\},\qquad0\le t\le|\Omega| .
\end{equation*}
A set $E\subset\Omega$ is an \emph{isoperimetric region} if
$\Per_\Omega(E)=I_\Omega(|E|)$. Clearly $I_\Omega(0)=I_\Omega(|\Omega|)=0$,
and $I_\Omega(t)=I_\Omega(|\Omega|-t)$, since the map $E\mapsto\Omega\setminus E$
is a bijection between admissible sets of measure $t$ and $|\Omega|-t$
which preserves the relative perimeter.

\begin{theorem}[\cite{Kuwert,RV}]\label{thm:concavita}
If $\Omega\subset\R^n$ is a bounded convex domain, then $I_\Omega$ is
continuous on $[0,|\Omega|]$ and $I_\Omega^{n/(n-1)}$ is concave on
$[0,|\Omega|]$.
\end{theorem}

For smooth convex domains this is due to Kuwert \cite{Kuwert}; Ritor\'e
and Vernadakis extended it to all convex bodies \cite[Corollary~4.2]{RV}
(see also \cite{Milman}).

\begin{lemma}\label{lem:rapporto-monotono}
If $\Omega$ is a bounded convex domain, then $t\mapsto I_\Omega(t)/t^{(n-1)/n}$
is nonincreasing on $(0,|\Omega|]$, and
\begin{equation}\label{eq:RV-lemma49}
 I_\Omega(t)\ge\frac{I_\Omega(|\Omega|/2)}{(|\Omega|/2)^{(n-1)/n}}
 \min\{t,|\Omega|-t\}^{(n-1)/n},\qquad0\le t\le|\Omega| .
\end{equation}
\end{lemma}

\begin{proof}
Let $Y(t)=I_\Omega^{n/(n-1)}(t)$, $t \in (0,|\Omega|)$. Then $Y$  is concave with $Y(0)=0$. For
$0<t_1<t_2\le|\Omega|$, concavity gives
$Y(t_1)\ge\frac{t_1}{t_2}Y(t_2)$, i.e.\ $Y(t)/t$ is nonincreasing, and so
is $I_\Omega(t)/t^{(n-1)/n}=(Y(t)/t)^{(n-1)/n}$. For $t\le|\Omega|/2$,
\eqref{eq:RV-lemma49} follows by comparison with $t=|\Omega|/2$; for
$t>|\Omega|/2$ it follows by symmetry. (Inequality \eqref{eq:RV-lemma49}
also appears in \cite[Lemma~4.9]{RV}.)
\end{proof}

\begin{proposition}\label{prop:bisezione}
If $\Omega$ is a bounded, convex domain, then
\begin{equation}\label{eq:K-bisezione}
 K_n(\Omega)=\frac{I_\Omega(|\Omega|/2)}{(|\Omega|/2)^{(n-1)/n}} .
\end{equation}
Moreover, there exists an isoperimetric region $E^*\subset\Omega$ with $|E^*|=|\Omega|/2$ which attains the infimum in \eqref{eq:K}.
\end{proposition}

\begin{proof}
Let $m=|\Omega|/2$. If $0<|E|<|\Omega|$, then by \eqref{eq:RV-lemma49}
\[
 \Per_\Omega(E)\ge I_\Omega(|E|)\ge\frac{I_\Omega(m)}{m^{(n-1)/n}}
 \min\{|E|,|\Omega\setminus E|\}^{(n-1)/n},
\]
whence $K_n(\Omega)\ge I_\Omega(m)/m^{(n-1)/n}$. Conversely, every $E$ with
$|E|=m$ is admissible in \eqref{eq:K}, with
$\min\{|E|,|\Omega\setminus E|\}=m$, which gives the opposite inequality.
Isoperimetric regions of any prescribed volume exist by the direct
method: $BV(\Omega)$ is compactly embedded in $L^1(\Omega)$
\cite[Theorem~3.23]{AFP}, the relative perimeter is lower semicontinuous,
and $L^1$ convergence preserves the volume constraint (see also
\cite[Lemma~2.3]{RV}). An isoperimetric region of measure $m$ attains
$I_\Omega(m)$, hence $K_n(\Omega)$.
\end{proof}


\section{Aviny\'o's estimate}
\label{sec:avinyo}

\subsection{The statement and its relevance}

Theorem~3.4, formula~(3.8), of \cite{Avinyo} asserts that, if$\Omega \subset \R^n$ is a Lipschitz
domain, then for every $p>1$ and every $1\le\alpha\le n/(n-1)$, the following estimate from below holds true:
\begin{equation}\label{eq:original}
 \mu_{1,p}(\Omega)\,|\Omega|^{p-p/\alpha}
 \ge
 \Bigl(\frac{\alpha\,2^{1-1/\alpha}\gamma_\alpha(\Omega)}{p}\Bigr)^p.
\end{equation}
 For $\alpha=n/(n-1)$ this becomes
\begin{equation}\label{eq:original-K}
 \mu_{1,p}(\Omega)\ge C_{\mathrm A}(n,p)\,
 \frac{K_n(\Omega)^p}{|\Omega|^{p/n}},
 \qquad
 C_{\mathrm A}(n,p)=2^{p/n}\Bigl(\frac{n}{p(n-1)}\Bigr)^p.
\end{equation}
The ratio between the constants in \eqref{eq:original-K} and
\eqref{eq:BCT-intro} is
\begin{equation*}\label{eq:rapporto}
 \frac{C_{\mathrm A}(n,p)}{C_{\mathrm{BCT}}(n,p)}
 =\frac{n^p}{\Lam}\Bigl(\frac n{p(n-1)}\Bigr)^p .
\end{equation*}
Since $\lim_{p\downarrow1}\Lam=n$ (see
\cite[Corollary~6 and Remark~5]{KawohlFridman}),
\[
 \lim_{p\downarrow1}\frac{C_{\mathrm A}(n,p)}{C_{\mathrm{BCT}}(n,p)}
 =\frac n{n-1}>1,
\]
so that $C_{\mathrm A}(n,p)>C_{\mathrm{BCT}}(n,p)$ for $1<p<1+\varepsilon_n$
and some $\varepsilon_n>0$. If \eqref{eq:original-K} held for these
exponents, it would strictly improve \eqref{eq:BCT-intro}, in
contradiction with Theorem~\ref{thm:main}. The following counterexample
and the statement of Theorem~\ref{thm:corrected} remove this
contradiction.

\subsection{A counterexample}

\begin{proposition}\label{prop:counterexample}
Let $\Omega_{\pi/6}\subset\R^2$ be the rhombus with unit side and acute
angle $\pi/6$. Then
\begin{equation}\label{eq:contradiction}
 \mu_{1,3/2}(\Omega_{\pi/6})
 \le\frac{20\sqrt2}{7\cos^{3/2}(\pi/12)}
 <\Bigl(\frac83\Bigr)^{3/2},
\end{equation}
whereas \eqref{eq:original-K} would give
$\mu_{1,3/2}(\Omega_{\pi/6})\ge(8/3)^{3/2}$.
\end{proposition}

\begin{proof}
Let $a=\cos\pi/12$ and $b=\sin\pi/12$, so that
\[
 \Omega_{\pi/6}=\Bigl\{(x,y)\in\R^2:\ \frac{|x|}a+\frac{|y|}b<1\Bigr\},
\]
with vertices $(\pm a,0)$ and $(0,\pm b)$. Clearly, since $a^2+b^2=1$, the sides
have unit length. We recall Cianchi's formula \cite{Cianchi}: for a
bounded convex planar domain that is symmetric with respect to a point,
\begin{equation}\label{eq:cianchi}
 K_2(\Omega)^2=\frac{2w(\Omega)^2}{|\Omega|},
\end{equation}
where $w(\Omega)$ is the minimal width of $\Omega$. Since the side has unit length,
the minimal width equals the height relative to a side, which equals the
area $2ab=\frac12$. Hence
\begin{equation*}\label{eq:exact-geometry}
 |\Omega_{\pi/6}|=w(\Omega_{\pi/6})=\frac12,
 \qquad
 K_2(\Omega_{\pi/6})^2=1,
 \qquad
 \frac{K_2(\Omega_{\pi/6})^2}{|\Omega_{\pi/6}|}=2,
\end{equation*}
and \eqref{eq:original-K} with $n=2$, $p=3/2$ would give
\begin{equation*}\label{eq:alleged-lower}
 \mu_{1,3/2}(\Omega_{\pi/6})
 \ge2^{3/4}\Bigl(\frac43\Bigr)^{3/2}\frac1{(1/2)^{3/4}}
 =\Bigl(\frac83\Bigr)^{3/2}.
\end{equation*}
We use a two-cap test function with the explicit profile
$(1-r^2/a^2)_+$:
\begin{equation*}\label{eq:test}
 \Phi(x,y)=
 \Bigl(1-\frac{(x-a)^2+y^2}{a^2}\Bigr)_+
 -\Bigl(1-\frac{(x+a)^2+y^2}{a^2}\Bigr)_+ .
\end{equation*}
Each term is Lipschitz and vanishes outside the disc of radius $a$
centred at $(a,0)$, respectively $(-a,0)$; the two open discs are
disjoint and their closures meet only at the origin. The function $\Phi$
is odd in $x$, and by the symmetry of the rhombus
$\int_{\Omega_{\pi/6}}|\Phi|^{p-2}\Phi=0$; hence it is admissible in
\eqref{eq:rayleigh}. The intersection of the rhombus with the disc
centred at the vertex $(a,0)$ is exactly the sector
\[
 (x,y)=(a-r\cos\varphi,\,r\sin\varphi),\qquad 0<r<a,\quad
 -\frac{\pi}{12}<\varphi<\frac{\pi}{12}.
\]
On each of the two sectors
$|\Phi|=1-r^2/a^2$ and $|\nabla\Phi|=2r/a^2$, so that
\begin{align*}
 \int_{\Omega_{\pi/6}}|\nabla\Phi|^p\,dxdy
 &=\frac{\pi}{3}\int_0^a\Bigl(\frac{2r}{a^2}\Bigr)^pr\,dr
 =\frac{(\pi/3)\,2^p}{p+2}\,a^{2-p},\\
 \int_{\Omega_{\pi/6}}|\Phi|^p\,dxdy
 &=\frac{\pi}{3}\int_0^a\Bigl(1-\frac{r^2}{a^2}\Bigr)^pr\,dr
 =\frac{(\pi/6)\,a^2}{p+1}.
\end{align*}
By \eqref{eq:rayleigh}, we get
\[
 \mu_{1,p}(\Omega_{\pi/6})\le\frac{2^{p+1}(p+1)}{(p+2)\cos^p(\pi/12)},
 \]
and, in particular,
\[
 \mu_{1,3/2}(\Omega_{\pi/6})\le\frac{20\sqrt2}{7\cos^{3/2}(\pi/12)}.
\]
Since
\[
 \cos^3(\pi/12)=\frac{3\sqrt6+5\sqrt2}{16}>\frac{71}{80}>\frac{675}{784},
\]
we get \eqref{eq:contradiction}.
\end{proof}

\subsection{The incorrect step}

The proof of \cite[Theorem~3.4]{Avinyo} refers to that of
\cite[Theorem~3.1]{Avinyo}, where a double application of H\"older's
inequality appears in formula~(3.4), p.~179;
the step in question is
\[
 \Bigl(\int_{\{v>0\}}v^{(q-1)p'}\,dx\Bigr)^{1/p'}
 \le\norm{v}{p}^{q-1}\,|\{v>0\}|^{1-1/\alpha}, \qquad q=p/\alpha,
\]
which requires $(q-1)p'\ge0$, that is $p\ge\alpha$. If $p<\alpha$ the
exponent is negative, and the inequality does not follow from H\"older's
inequality and is false in general. The proof below treats the two
cases separately.

\subsection{A corrected statement}

\begin{theorem}\label{thm:corrected}
Let $\Omega \subset \R^n$ be a bounded Lipschitz domain. Then for every $p>1$ and every $1\le\alpha\le n/(n-1)$, it holds
\begin{equation}\label{eq:corrected-general}
 \mu_{1,p}(\Omega)\,|\Omega|^{p-p/\alpha}
 \ge\Bigl(2^{1-1/\alpha}\gamma_\alpha(\Omega)\,
 \frac{\min\{p,\alpha\}}p\Bigr)^p .
\end{equation}
\end{theorem}
\begin{remark}
For $p\ge\alpha$ this is \eqref{eq:original}; for $1<p<\alpha$ the factor
$\alpha/p$ is replaced by $1$.
\end{remark}

\begin{proof}
Recall \eqref{eq:gamma}, write $\gamma_\alpha=\gamma_\alpha(\Omega)$ and assume
$\gamma_\alpha>0$. We first observe that, for every nonnegative $f\in W^{1,1}(\Omega)$ with
$|\{f>0\}|\le|\Omega|/2$, by Lemma 1, Section 1.3.3, Chap. 1 in \cite{M}, we get
\begin{eqnarray}\label{eq:sobolev}
 \gamma_\alpha\norm f\alpha&=&\gamma_\alpha \left(\alpha \int_0^\infty t^{\alpha-1}|\{f>t\}|\, dt\right)^{1/\alpha} \notag
 \\
 &\le&\gamma_\alpha\int_0^\infty |\{f>t\}|^{1/\alpha}\,dt
 \\
 &\le& \int_0^\infty P_\Omega(\{f>t\})\, dt=\int_\Omega|\nabla f|\,dx. \notag
\end{eqnarray}

Now, let $0\le v\in W^{1,p}(\Omega)$, $v\not\equiv0$, with
$s=|\{v>0\}|\le|\Omega|/2$. We claim
\begin{equation}\label{eq:small-support}
 \frac{\int_\Omega|\nabla v|^p}{\int_\Omega v^p}
 \ge\Bigl(\gamma_\alpha\frac{\min\{p,\alpha\}}p\Bigr)^p
 s^{-p+p/\alpha}.
\end{equation}
If $p>\alpha$, let $q=p/\alpha>1$ and $p'=p/(p-1)$. Applying
\eqref{eq:sobolev} to $f=v^q$ and then H\"older's inequality twice, we get
\begin{align*}
 \gamma_\alpha\norm vp^q
 &\le q\int_{\{v>0\}}v^{q-1}|\nabla v|
 \le q\norm{\nabla v}p\Bigl(\int_{\{v>0\}}v^{(q-1)p'}\Bigr)^{1/p'}\\
 &\le q\norm{\nabla v}p\norm vp^{q-1}s^{1-1/\alpha},
\end{align*}
where the last step uses $0<(q-1)p'\le p$ and
$\frac1{p'}-\frac{q-1}p=1-\frac1\alpha$ (for $\alpha=1$ the exponent
$(q-1)p'$ equals $p$ and no further H\"older inequality is needed).
Dividing by $\norm vp^{q-1}$ and recalling $1/q=\alpha/p$ gives
\eqref{eq:small-support}.
If $p\le\alpha$, we apply \eqref{eq:sobolev} directly to
$v$ and H\"older's inequality on $\{v>0\}$ gives
\[
 \norm vp\le s^{\frac1p-\frac1\alpha}\norm v\alpha
 \le\gamma_\alpha^{-1}s^{\frac1p-\frac1\alpha}\int_{\{v>0\}}|\nabla v|
 \le\gamma_\alpha^{-1}s^{1-\frac1\alpha}\norm{\nabla v}p ,
\]
which is \eqref{eq:small-support} with $\min\{p,\alpha\}/p=1$.

Finally, let $u$ be an eigenfunction for $\mu_{1,p}(\Omega)$. It changes
sign, and up to replacing $u$ by $-u$ we may assume
$|\{u>0\}|\le|\Omega|/2$. Testing the weak form of the equation with
$v=u_+$ gives $\int|\nabla v|^p=\mu_{1,p}(\Omega)\int v^p$, and
\eqref{eq:small-support} with $s\le|\Omega|/2$ yields
\eqref{eq:corrected-general}.
\end{proof}

For $\alpha=n/(n-1)$, Theorem~\ref{thm:corrected} gives
\begin{equation}\label{eq:corrected-K}
 \mu_{1,p}(\Omega)\ge2^{p/n}\Bigl(\frac{\min\{p,n/(n-1)\}}p\Bigr)^p
 \frac{K_n(\Omega)^p}{|\Omega|^{p/n}},
\end{equation}
which coincides with \eqref{eq:original-K} for $p\ge n/(n-1)$ and
reduces to $\mu_{1,p}(\Omega)\ge2^{p/n}K_n(\Omega)^p|\Omega|^{-p/n}$ for
$1<p<n/(n-1)$. By Theorem~\ref{thm:main}, the constant in
\eqref{eq:corrected-K} never exceeds $C_{\mathrm{BCT}}(n,p)$; whether it is
optimal for $1<p<n/(n-1)$ is a different question, which we do not
address. For $p=2$ one has $p\ge n/(n-1)$ in every dimension $n\ge2$, so
the missing restriction is automatically satisfied and the linear result
of \cite{AvinyoMora} is not affected.


\section{Rotated rhombi}
\label{sec:rombi}

\subsection{The double cones}

For $0<\beta<\pi/2$ let
\[
a_\beta=\cos(\beta/ 2),\qquad b_\beta=\sin (\beta/2),
\]
and define the double cone of revolution
\begin{equation}\label{eq:rombo-ruotato}
 \G_\beta^{(n)}=\Bigl\{(x,z)\in\R\times\R^{n-1}:\ |x|<a_\beta,\
 |z|<b_\beta\Bigl(1-\frac{|x|}{a_\beta}\Bigr)\Bigr\}.
\end{equation}
For $n=2$ it is the rhombus $\Omega_\beta$ with unit side and acute angle
$\beta$; for $n\ge3$ it is the orbit of this rhombus, placed in the
$(x,z_1)$-plane, under the rotations of the transverse variables, so
that every meridian section through the $x$-axis is the rhombus and every
section orthogonal to the axis is a ball of $\R^{n-1}$. The two
half-cones have height $a_\beta$, base radius $b_\beta$ and slant height
one; $\G_\beta^{(n)}$ is convex and invariant under the reflection
$\rho(x,z)=(-x,z)$. By Fubini's theorem,
\begin{equation}\label{eq:volume-ruotato}
 |\G_\beta^{(n)}|=2\int_0^{a_\beta}\omega_{n-1}b_\beta^{n-1}
 \Bigl(1-\frac x{a_\beta}\Bigr)^{n-1}dx
 =\frac{2\omega_{n-1}}n\,a_\beta b_\beta^{n-1}.
\end{equation}

\subsection{Two competitors}

We first note that the equatorial cut $\{x=0,\ |z|<b_\beta\}$ halves the volume and has
measure $\omega_{n-1}b_\beta^{n-1}$; hence
\begin{equation}\label{eq:equatore-ruotato}
 K_n(\G_\beta^{(n)})\le
 \frac{\omega_{n-1}b_\beta^{n-1}}{(\omega_{n-1}a_\beta b_\beta^{n-1}/n)^{(n-1)/n}}
 =n^{\frac{n-1}n}\omega_{n-1}^{\frac1n}\tan^{\frac{n-1}n}( \beta /2).
\end{equation}

A second competitor is given by small sectors at the vertices. Let
\[
 A_\beta=\{\xi\in\mathbb S^{n-1}:\ \angle(\xi,-e_1)<\beta/2\},
 \qquad\sigma_\beta=\Hh^{n-1}(A_\beta).
\]
In polar coordinates centred at the vertex $a_\beta e_1$, with
$\varphi\in[0,\beta/2)$ the angle from the inward axis $-e_1$, the
half-cone $\G_\beta^{(n)}\cap\{x>0\}$ is
\begin{equation}\label{eq:half-cone-polar}
 \{a_\beta e_1+r\xi:\ \xi\in A_\beta,\ 0<r<a_\beta/\cos\varphi\},
\end{equation}
while, for
$0<R\le a_\beta$, the set
\begin{equation}\label{eq:ball-cap-sector}
 B_R(a_\beta e_1)\cap\G_\beta^{(n)}
 =\{a_\beta e_1+r\xi:\ \xi\in A_\beta,\ 0<r<R\},
\end{equation}
is a spherical sector, with relative perimeter $\sigma_\beta R^{n-1}$ and
volume $\sigma_\beta R^n/n$. Choosing $R$ small enough so that this volume
does not exceed $|\G_\beta^{(n)}|/2$, we get
\begin{equation}\label{eq:vertex-upper}
 K_n(\G_\beta^{(n)})\le n^{\frac{n-1}n}\sigma_\beta^{\frac1n}.
\end{equation}

\begin{corollary}
\label{cor:equator-not-optimal}
For every $0<\beta<\pi/2$,
\[
 K_n(\G_\beta^{(n)})\le n^{\frac{n-1}n}\sigma_\beta^{\frac1n}
 <n^{\frac{n-1}n}\omega_{n-1}^{\frac1n}\tan^{\frac{n-1}n}(\beta/2) ,
\]
so the equatorial section does not bound an isoperimetric region of
volume $|\G_\beta^{(n)}|/2$.
\end{corollary}

\begin{proof}
It suffices to observe that, since $\sin\varphi\le\varphi$ and $\beta/2<\tan(\beta/2)$,
\[
 \sigma_\beta=(n-1)\omega_{n-1}\int_0^{\beta/2}\sin^{n-2}\varphi\,d\varphi
 \le\omega_{n-1}(\beta/2)^{n-1}<\omega_{n-1}\tan^{n-1}(\beta/2),
\]
and hence apply \eqref{eq:vertex-upper}.
\end{proof}

Since $\sigma_\beta=\omega_{n-1}(\beta/2)^{n-1}(1+O(\beta^2))$, the two
competitors have the same leading term, which is the one in
Theorem~\ref{thm:K}. Neither of them, however, gives a lower bound.

\subsection{Reduction to a bisection problem}

Let
\[
 I_\beta=I_{\G_\beta^{(n)}}\bigl(|\G_\beta^{(n)}|/2\bigr).
\]
By Proposition~\ref{prop:bisezione}, \eqref{eq:K-bisezione} and \eqref{eq:volume-ruotato},
$K_n(\G_\beta^{(n)})=I_\beta(\omega_{n-1}a_\beta b_\beta^{n-1}/n)^{-(n-1)/n}$,
and a computation identical to \eqref{eq:equatore-ruotato} shows that the
asymptotic formula in Theorem~\ref{thm:K} is equivalent to
\begin{equation}\label{eq:obiettivo-bisezione}
 \lim_{\beta\downarrow0}\frac{I_\beta}{b_\beta^{n-1}}=\omega_{n-1}.
\end{equation}
The equatorial cut gives
\begin{equation}\label{eq:limsup}
 \limsup_{\beta\downarrow0}\frac{I_\beta}{b_\beta^{n-1}}\le\omega_{n-1},
\end{equation}
so it remains to prove the opposite inequality for the $\liminf$: no
hypersurface dividing $\G_\beta^{(n)}$ into two parts of equal volume
can have asymptotically smaller area than the equatorial disc.

\subsection{The change of variables}
\label{sec:cambio-variabili}

To study bisections of $\G_\beta^{(n)}$ we map all double cones onto a
fixed one. Let
\begin{equation*}\label{eq:T}
 T=\bigl\{(u,v)\in\R\times\R^{n-1}:\ |u|+|v|<1\bigr\},
 \qquad
 L=L_\beta=\operatorname{diag}(a,b,\dots,b),
\end{equation*}
where $a=a_\beta$, $b=b_\beta$. The domain
$T$ is convex, hence Lipschitz; its section at height $u$ is the ball
$T_u=\{v\in\R^{n-1}:\ |v|<1-|u|\}$, of measure
\begin{equation*}\label{eq:peso-w}
 w(u)=\omega_{n-1}(1-|u|)^{n-1},
 \qquad |T|=\int_{-1}^1w=\frac{2\omega_{n-1}}n .
\end{equation*}
Moreover,  $\G_\beta^{(n)}=LT$, since
$(x,z)=L(u,v)$ means $x=au$, $z=bv$, and $|x|/a+|z|/b=|u|+|v|$. For $E\subset\G_\beta^{(n)}$ we set $\widetilde E=L^{-1}E\subset T$. Since
$\det L=ab^{n-1}$,
\begin{equation}\label{eq:volume-trasformato}
 |E|=ab^{n-1}|\widetilde E|,\qquad\text{so that}\qquad
 |E|=\frac{|\G_\beta^{(n)}|}2\iff|\widetilde E|=\frac{|T|}2=\frac{\omega_{n-1}}n ;
\end{equation}
the volume constraint of the transformed problem does not depend on
$\beta$.

\begin{lemma}\label{lem:cambio-perimetro}
Let $E\subset\G_\beta^{(n)}$ be measurable and $\widetilde E=L^{-1}E$.
Then $E$ has finite perimeter in $\G_\beta^{(n)}$ if and only if
$\widetilde E$ has finite perimeter in $T$, and in this case, writing
$\nu_{\widetilde E}=(\nu_u,\nu_v)\in\R\times\R^{n-1}$ for the measure
theoretic outer normal,
\begin{equation*}\label{eq:J}
 \Per_{\G_\beta^{(n)}}(E)=b^{n-1}\J_\beta(\widetilde E),
 \qquad
 \J_\beta(\widetilde E)=\int_{T\cap\partial^*\widetilde E}
 \sqrt{\nu_u^2+\lambda^2|\nu_v|^2}\,d\Hh^{n-1},
\end{equation*}
with $\lambda=a/b=\cot(\beta/2)$.
\end{lemma}

\begin{proof}
If $f:\R^n\to\R^n$ is a diffeomorphism and $F$ has locally finite
perimeter, then $f(F)$ has locally finite perimeter and, for every open
set $U$,
\[
 \Per_{f(U)}(f(F))=\int_{U\cap\partial^*F}|\operatorname{cof}(\nabla f)\,
 \nu_F|\,d\Hh^{n-1}
\]
\cite[Proposition~17.1]{Maggi}. We apply this with
$f=L$, $F=\widetilde E$, $U=T$. Since
\[
 \operatorname{cof}L=(\det L)(L^{-1})^T
 =\operatorname{diag}(b^{n-1},ab^{n-2},\dots,ab^{n-2}),
\]
\[
 |(\operatorname{cof}L)\nu|=\sqrt{b^{2(n-1)}\nu_u^2+a^2b^{2(n-2)}|\nu_v|^2}
 =b^{n-1}\sqrt{\nu_u^2+\lambda^2|\nu_v|^2}.
\]
The equivalence of the finiteness of the perimeters follows by applying
the same formula to $f=L^{-1}$.
\end{proof}

The axial and transverse components $D_u\chi_{\widetilde E}$ and
$D_v\chi_{\widetilde E}$ of $D\chi_{\widetilde E}$ have total variations
$\int|\nu_u|\,d\Hh^{n-1}$ and $\int|\nu_v|\,d\Hh^{n-1}$ on
$T\cap\partial^*\widetilde E$. Since
$\sqrt{\nu_u^2+\lambda^2|\nu_v|^2}\ge\max\{|\nu_u|,\lambda|\nu_v|\}$, we get
\begin{equation}\label{eq:anisotropia}
 |D_u\chi_{\widetilde E}|(T)\le\J_\beta(\widetilde E),
 \qquad
 |D_v\chi_{\widetilde E}|(T)\le\frac1\lambda\,\J_\beta(\widetilde E).
\end{equation}
The equatorial cut $T\cap\{u>0\}$ has $\J_\beta=\omega_{n-1}$, in
agreement with \eqref{eq:equatore-ruotato}, and by
\eqref{eq:volume-trasformato}
\begin{equation*}\label{eq:I-beta-J}
 \frac{I_\beta}{b^{n-1}}=\inf\Bigl\{\J_\beta(\widetilde E):\
 \widetilde E\subset T,\ |\widetilde E|=\frac{\omega_{n-1}}n\Bigr\}.
\end{equation*}
As $\beta\downarrow0$, $\lambda\to\infty$: transverse normals become more
and more expensive, and one expects the limit configurations to be made
of full cross-sections.


\section{Proof of Theorem~\ref{thm:K}}
\label{sec:proof-K}

\subsection{Compactness and cylindrical structure of the limit}

Let
\[
 \ell=\liminf_{\beta\downarrow0}\frac{I_\beta}{b_\beta^{n-1}}
 \le\omega_{n-1},
\]
and choose $\beta_j\downarrow0$ with $I_{\beta_j}/b_{\beta_j}^{n-1}\to\ell$.
We write $a_j=a_{\beta_j}$, $b_j=b_{\beta_j}$, $L_j=L_{\beta_j}$ and
$\lambda_j=a_j/b_j=\cot(\beta_j/2)\to\infty$. By
Proposition~\ref{prop:bisezione}, for every $j$ there is an isoperimetric
region $E_j\subset\G_{\beta_j}^{(n)}$ with
$|E_j|=|\G_{\beta_j}^{(n)}|/2$ and $\Per_{\G_{\beta_j}^{(n)}}(E_j)=I_{\beta_j}$.
Let $\widetilde E_j=L_j^{-1}E_j$, $\chi_j=\chi_{\widetilde E_j}$ and
$\J_j=\J_{\beta_j}(\widetilde E_j)$. By \eqref{eq:volume-trasformato}
and Lemma~\ref{lem:cambio-perimetro},
\begin{equation}\label{eq:Jj}
 |\widetilde E_j|=\frac{\omega_{n-1}}n,\qquad
 \J_j=\frac{I_{\beta_j}}{b_j^{n-1}}\longrightarrow\ell,\qquad
 \J_j\le\omega_{n-1}.
\end{equation}

\begin{proposition}\label{prop:cilindro}
Up to a subsequence, $\chi_j\to\chi_F$ in $L^1(T)$, where $F\subset T$
satisfies
\begin{equation*}\label{eq:proprieta-F}
 |F|=\frac{\omega_{n-1}}n,\qquad|D_u\chi_F|(T)\le\ell,\qquad
 D_v\chi_F=0 .
\end{equation*}
Moreover, there exists a measurable set $A\subset(-1,1)$ with
$\int_Aw=\omega_{n-1}/n$ such that, up to null sets,
\begin{equation}\label{eq:F-sezioni}
 F=\{(u,v)\in T:\ u\in A\};
\end{equation}
that is, almost every section of $F$ orthogonal to the axis is either
empty or the whole section $T_u$.
\end{proposition}

\begin{proof}
\emph{Step 1: anisotropic bounds.} By \eqref{eq:anisotropia} and
\eqref{eq:Jj},
\begin{equation}\label{eq:stime-anisotrope}
 |D_u\chi_j|(T)\le\J_j\le\omega_{n-1},\qquad
 |D_v\chi_j|(T)\le\frac{\J_j}{\lambda_j}\le\frac{\omega_{n-1}}{\lambda_j}
 \longrightarrow0,
\end{equation}
and in particular $|D\chi_j|(T)\le2\omega_{n-1}$.

\emph{Step 2: compactness.} Since $T$ is a bounded Lipschitz domain,
$BV(T)$ is compactly embedded in $L^1(T)$ \cite[Theorem~3.23]{AFP}. Up
to a subsequence, $\chi_j\to g$ in $L^1(T)$ and almost everywhere; hence
$g$ takes only the values $0$ and $1$, i.e.\ $g=\chi_F$, and
$|F|=\lim_j|\widetilde E_j|=\omega_{n-1}/n$.

\emph{Step 3: lower semicontinuity.} The total variations of the
components are suprema of functionals that are continuous in $L^1(T)$:
\begin{align*}
 |D_u\chi|(T)&=\sup\Bigl\{\int_T\chi\,\partial_u\varphi\,du\,dv:\
 \varphi\in C^1_c(T),\ \|\varphi\|_\infty\le1\Bigr\},\\
 |D_v\chi|(T)&=\sup\Bigl\{\int_T\chi\,\operatorname{div}_v\Phi\,du\,dv:\
 \Phi\in C^1_c(T;\R^{n-1}),\ \|\Phi\|_\infty\le1\Bigr\}.
\end{align*}
Hence they are lower semicontinuous, and by \eqref{eq:stime-anisotrope}
\begin{equation}\label{eq:semicontinuita}
 |D_u\chi_F|(T)\le\liminf_j|D_u\chi_j|(T)\le\liminf_j\J_j=\ell,
 \qquad
 |D_v\chi_F|(T)=0 .
\end{equation}

\emph{Step 4: $F$ is a cylinder.} For $0<s<1$ let
$Q_s=(-s,s)\times B^{n-1}_{1-s}$, so that $Q_s\subset T$, since
$|u|+|v|<s+(1-s)=1$ on $Q_s$. Let $\theta_\varepsilon$ be a standard
mollifier in $\R^n$ and $f_\varepsilon=\chi_F*\theta_\varepsilon$, which
is smooth on $Q_s^\varepsilon=(-s+\varepsilon,s-\varepsilon)\times
B^{n-1}_{1-s-\varepsilon}$. Since $D_v\chi_F=0$ in $T$, we have
$\nabla_vf_\varepsilon=(D_v\chi_F)*\theta_\varepsilon=0$ in
$Q_s^\varepsilon$, and since the sections
$\{u\}\times B^{n-1}_{1-s-\varepsilon}$ are connected,
$f_\varepsilon(u,v)=h_\varepsilon(u)$ in $Q_s^\varepsilon$. For every
$s'<s$ and $r'<1-s$, and for $\varepsilon$ small, the cylinder
$Q'=(-s',s')\times B^{n-1}_{r'}$ is contained in $Q_s^\varepsilon$, and
\[
 \|f_\varepsilon-f_\delta\|_{L^1(Q')}
 =\omega_{n-1}r'^{\,n-1}\,\|h_\varepsilon-h_\delta\|_{L^1(-s',s')} .
\]
Since $f_\varepsilon\to\chi_F$ in $L^1(Q')$, the functions
$h_\varepsilon$ converge in $L^1(-s',s')$, and $\chi_F(u,v)=h(u)$ for
almost every $(u,v)\in Q'$. Exhausting $Q_s$ by countably many such
cylinders, we find $h_s$ with $\chi_F(u,v)=h_s(u)$ a.e.\ in $Q_s$; if
$s<s'$, then $Q_s\cap Q_{s'}=(-s,s)\times B^{n-1}_{1-s'}$, so that
$h_s=h_{s'}$ a.e.\ in $(-s,s)$. Every point of $T$ belongs to some
$Q_s$ with $s\in\mathbb Q$ (take $|u|<s<1-|v|$), hence there is a
measurable $h$ on $(-1,1)$ with $\chi_F(u,v)=h(u)$ a.e.\ in $T$. Since
$\chi_F$ takes only the values $0$ and $1$, by Fubini's theorem
$h=\chi_A$ a.e.\ for a measurable $A\subset(-1,1)$, which gives
\eqref{eq:F-sezioni}; finally $\int_Aw=|F|=\omega_{n-1}/n$.
\end{proof}

\begin{proposition}\label{prop:A-loc-finito}
The set $A$ has locally finite perimeter in $(-1,1)$; more precisely,
for every $0<r<1$,
\[
 |D\chi_A|((-r,r))\le\frac{\ell}{\omega_{n-1}(1-r)^{n-1}} .
\]
\end{proposition}

\begin{proof}
Fix $0<r<1$, $\psi\in C^1_c((-r,r))$ and
$\eta\in C^1_c(B^{n-1}_{1-r})$ with $\eta\ge0$. The product
$\varphi(u,v)=\psi(u)\eta(v)$ belongs to $C^1_c(T)$, because its support
is a compact subset of $(-r,r)\times B^{n-1}_{1-r}\subset T$, where
$|u|+|v|<r+(1-r)=1$. Since $\chi_F(u,v)=\chi_A(u)$ almost everywhere in
$T$, Fubini's theorem gives
\[
 \int_T\chi_F\,\partial_u\varphi\,du\,dv
 =\Bigl(\int_A\psi'(u)\,du\Bigr)\Bigl(\int_{B^{n-1}_{1-r}}\eta(v)\,dv\Bigr).
\]
On the other hand, by the definition of distributional derivative and by
\eqref{eq:semicontinuita},
\[
 \Bigl|\int_T\chi_F\,\partial_u\varphi\,du\,dv\Bigr|
 =\Bigl|\int_T\varphi\,d(D_u\chi_F)\Bigr|
 \le\|\varphi\|_\infty|D_u\chi_F|(T)\le\ell\,\|\psi\|_\infty\|\eta\|_\infty .
\]
Choosing $\eta_k\in C^1_c(B^{n-1}_{1-r})$ with $0\le\eta_k\le1$ and
$\eta_k\uparrow\chi_{B^{n-1}_{1-r}}$, and using the monotone convergence theorem, we obtain
\[
 \Bigl|\int_A\psi'(u)\,du\Bigr|\le\frac{\ell}{\omega_{n-1}(1-r)^{n-1}}
 \|\psi\|_\infty .
\]
Taking the supremum over $\psi\in C^1_c((-r,r))$ with
$\|\psi\|_\infty\le1$ gives the claim.
\end{proof}

\subsection{Sets of locally finite perimeter on an interval}

For an open interval $I\subset\R$ and a measurable $B\subset\R$ we write
$\Per_I(B)=\sup\{\int_B\psi'\,du:\ \psi\in C^1_c(I),\ \|\psi\|_\infty\le1\}
=|D\chi_B|(I)$. We shall use the following classical description of sets of finite
perimeter on the real line.

\begin{lemma}[{\cite[Proposition~3.52]{AFP}}]\label{lem:struttura}
Let $I\subset\R$ be a bounded open interval and let $B\subset\R$ be
measurable with $\Per_I(B)<\infty$. Then $B\cap I$ is equivalent to the
intersection with $I$ of a finite union of pairwise disjoint closed
intervals, and $\Per_I(B)$ equals the number of their endpoints lying in
$I$. In particular, if $t_1<\dots<t_N$ are these endpoints, then
$\chi_B$ is almost everywhere constant on each connected component of
$I\setminus\{t_1,\dots,t_N\}$, with different values on adjacent
components.
\end{lemma}

Let now $B\subset(-1,1)$ have locally finite perimeter in $(-1,1)$. We
call $t\in(-1,1)$ a \emph{jump point} of $B$ if
$0<|B\cap(t-\varepsilon,t+\varepsilon)|<2\varepsilon$ for every
$\varepsilon>0$, and we denote by $J_B$ the set of jump points. Applying
Lemma~\ref{lem:struttura} on $(-r,r)$ for every $r<1$, we see that
$J_B\cap(-r,r)$ is finite, so that jump points can accumulate only at
$\pm1$; that $\chi_B$ is almost everywhere constant on each component of
$(-1,1)\setminus J_B$, with different values on adjacent components; and
that, up to null sets, $B$ is the union of the components $(a_i,b_i)$ of
$(-1,1)\setminus J_B$ on which $\chi_B=1$, each point of $J_B$ being an
endpoint of exactly one of them. We set
\[
 \Per_w(B)=\sum_{s\in J_B}w(s)\in[0,+\infty].
\]

\subsection{The axial variation of cylinders}

\begin{lemma}\label{lem:cilindri}
Let $B\subset(-1,1)$ have locally finite perimeter in $(-1,1)$, and let
$G=\{(u,v)\in T:\ u\in B\}$. Then $|D_u\chi_G|(T)\ge\Per_w(B)$.
\end{lemma}

\begin{proof}
Fix $0<r<1$ and let $J_B\cap(-r,r)=\{s_1,\dots,s_m\}$. Fix $\delta>0$
such that the intervals $(s_k-\delta,s_k+\delta)$ are contained in
$(-r,r)$, pairwise disjoint, and contain no other jump point. On each of
them $\chi_B$ coincides almost everywhere either with
$\chi_{(s_k,s_k+\delta)}$, in which case we set $\sigma_k=-1$, or with
$\chi_{(s_k-\delta,s_k)}$, in which case we set $\sigma_k=+1$. Let
$\eta\in C^1_c((-\delta,\delta))$ with $0\le\eta\le1$ and $\eta(0)=1$,
let $\zeta_k\in C^1_c(B^{n-1}_{1-|s_k|-\delta})$ with $0\le\zeta_k\le1$,
and
\[
 \varphi(u,v)=\sum_{k=1}^m\sigma_k\,\eta(u-s_k)\,\zeta_k(v).
\]
The $k$-th term has compact support in
$\{|u-s_k|<\delta\}\times B^{n-1}_{1-|s_k|-\delta}\subset T$, and the
supports are pairwise disjoint, so $\varphi\in C^1_c(T)$ and
$\|\varphi\|_\infty\le1$. Since $\chi_G(u,v)=\chi_B(u)$, Fubini's theorem
gives
\[
 \int_T\chi_G\,\partial_u\varphi\,du\,dv
 =\sum_{k=1}^m\sigma_k\Bigl(\int\zeta_k\Bigr)
 \int_{s_k-\delta}^{s_k+\delta}\chi_B(u)\,\eta'(u-s_k)\,du
 =\sum_{k=1}^m\int\zeta_k ,
\]
since the last integral equals $\eta(\delta)-\eta(0)=-1$ if
$\sigma_k=-1$ and $\eta(0)-\eta(-\delta)=1$ if $\sigma_k=+1$. Hence
$|D_u\chi_G|(T)\ge\sum_k\int\zeta_k$. Letting $\zeta_k$ increase to the
characteristic function of $B^{n-1}_{1-|s_k|-\delta}$, then
$\delta\to0$, and finally $r\to1$, we obtain the claim.
\end{proof}

\subsection{A weighted isoperimetric inequality on the interval}

\begin{lemma}\label{lem:pesato}
Let $B\subset(-1,1)$ have locally finite perimeter in $(-1,1)$, with
$\int_Bw=\omega_{n-1}/n$. Then
\[
 \Per_w(B)=\sum_{s\in J_B}\omega_{n-1}(1-|s|)^{n-1}\ge\omega_{n-1},
\]
with equality if and only if, up to null sets, $B=(-1,0)$ or $B=(0,1)$.
\end{lemma}

\begin{proof}
Let $\mathsf m(E)=\int_Ew$ and, for $t\in[-1,1]$, let
\[
 g(t)=\int_{|t|}^1\omega_{n-1}(1-s)^{n-1}\,ds=\frac{\omega_{n-1}}n(1-|t|)^n ,
\]
be the volume of the tip of $T$ beyond the section at height $|t|$. By
symmetry, $\mathsf m((-1,t))=g(t)$ for $t\le0$ and $\mathsf m((t,1))=g(t)$
for $t\ge0$; moreover $\mathsf m((-1,1))=2g(0)=|T|$ and
$\mathsf m(B)=\mathsf m((-1,1)\setminus B)=g(0)$. A direct computation
gives
\begin{equation}\label{eq:peso-punta}
 w(t)=k\,g(t)^{\frac{n-1}n},\qquad k=n^{\frac{n-1}n}\omega_{n-1}^{\frac1n}.
\end{equation}

\emph{Case 1: $0\in J_B$.} Then $\Per_w(B)\ge w(0)=\omega_{n-1}$.

\emph{Case 2: $0\notin J_B$.} Then $0$ belongs to a component
$(t_1,t_2)$ of $(-1,1)\setminus J_B$, which is a component either of $B$
or of $(-1,1)\setminus B$; since both sets have weighted measure $g(0)$
and the same jump points, we may assume it is a component of $B$. We
cannot have $t_2=1$: otherwise, since $t_1<0$,
$\mathsf m((t_1,1))=2g(0)-g(t_1)>g(0)=\mathsf m(B)$; similarly
$t_1\ne-1$. Hence $-1<t_1<0<t_2<1$, $t_1,t_2\in J_B$, and
\[
 2g(0)=\mathsf m((-1,t_1))+\mathsf m((t_1,t_2))+\mathsf m((t_2,1))
 =g(t_1)+\mathsf m((t_1,t_2))+g(t_2),
\]
so that, since $(t_1,t_2)\subset B$,
\begin{equation}\label{eq:b1}
 g(t_1)+g(t_2)=2g(0)-\mathsf m((t_1,t_2))\ge2g(0)-\mathsf m(B)=g(0).
\end{equation}
The function $s\mapsto s^{(n-1)/n}$ is strictly concave and vanishes at $0$, hence
it is subadditive on $[0,\infty)$, strictly if both arguments are
positive. From \eqref{eq:peso-punta} and \eqref{eq:b1} we deduce
\begin{align*}
 \Per_w(B)&\ge w(t_1)+w(t_2)
 =k\bigl(g(t_1)^{\frac{n-1}n}+g(t_2)^{\frac{n-1}n}\bigr)\\
 &>k\bigl(g(t_1)+g(t_2)\bigr)^{\frac{n-1}n}\ge k\,g(0)^{\frac{n-1}n}
 =\omega_{n-1}.
\end{align*}

\emph{Equality.} In Case~2 the inequality is strict. If
$\Per_w(B)=\omega_{n-1}$, then $0\in J_B$ and
$\sum_{s\in J_B\setminus\{0\}}w(s)=0$, so $J_B=\{0\}$ and $B$ is one of the
two halves. Conversely, $\Per_w((-1,0))=\Per_w((0,1))=w(0)=\omega_{n-1}$.
\end{proof}

\begin{remark}
Identity \eqref{eq:peso-punta} says that, for the weighted measure $w\,dt$, the tails $\{|s|>|t|\}$ have exactly the isoperimetric profile $k\,m^{(n-1)/n}$; the subadditivity of $s\mapsto s^{(n-1)/n}$ then shows that it is never convenient to cut twice.
\end{remark}

\subsection{Conclusion}

\begin{proof}[Proof of Theorem~\ref{thm:K}]
By Propositions~\ref{prop:cilindro} and~\ref{prop:A-loc-finito}, the
set $A$ has locally finite perimeter in $(-1,1)$ and
$\int_Aw=\omega_{n-1}/n$, and $F$ is the cylinder over $A$. By
\eqref{eq:stime-anisotrope}, \eqref{eq:semicontinuita},
Lemma~\ref{lem:cilindri} and Lemma~\ref{lem:pesato},
\[
 \ell=\lim_j\J_j\ge\liminf_j|D_u\chi_j|(T)\ge|D_u\chi_F|(T)
 \ge\Per_w(A)\ge\omega_{n-1}.
\]
Together with \eqref{eq:limsup}, this proves
\eqref{eq:obiettivo-bisezione}, which is equivalent to the asymptotic
formula of Theorem~\ref{thm:K}.

For the limit shape, let $\beta_j\downarrow0$ be arbitrary and let $E_j$
be isoperimetric regions of half volume. By
\eqref{eq:obiettivo-bisezione}, $\J_j\to\omega_{n-1}$, so that
Propositions~\ref{prop:cilindro} and~\ref{prop:A-loc-finito} hold with
$\ell=\omega_{n-1}$. The chain above becomes a chain of equalities; in
particular $\Per_w(A)=\omega_{n-1}$, and by the equality case of
Lemma~\ref{lem:pesato} $A=(-1,0)$ or $A=(0,1)$. Hence every subsequence of
$(\widetilde E_j)$ has a further subsequence converging in $L^1(T)$ to
$T\cap\{u<0\}$ or to $T\cap\{u>0\}$.
\end{proof}


\section{Neumann eigenvalues of thin double cones: proof of
Theorems~\ref{thm:mu} and~\ref{thm:main}}
\label{sec:proof-main}

Throughout this section $n\ge2$, $p>1$ and $0<\beta<\pi/2$ are fixed. We denote
$a=a_\beta=\cos(\beta/2)$, $G=\G_\beta^{(n)}$
and $V=ae_1$, and we recall that $C_\beta=G\cap\{x>0\}$ and
$\Sigma_\beta=G\cap\{x=0\}$.

We recall that the first Dirichlet eigenfunction of the $p$-Laplacian in the unit ball $B^n_1$ is radially symmetric
\cite{Bhattacharya}; see also \cite{Lindqvist} for the simplicity of
$\lambda_{1,p}$.



\subsection{Mixed problems on half-cones and sectors}

Let $\Gamma_\beta=\{V+r\xi:\ r>0,\ \xi\in A_\beta\}$ be the open
circular cone with vertex $V$, axis $-e_1$ and opening $\beta$,
and for $R>0$ let $S^R=\Gamma_\beta\cap B_R(V)$ be the spherical sector
of radius $R$; its boundary consists of a lateral part, contained in
$\partial\Gamma_\beta$, and of the spherical cap
$\Gamma_\beta\cap\partial B_R(V)$. By \eqref{eq:half-cone-polar},
\[
 C_\beta=\{V+r\xi:\ \xi\in A_\beta,\ 0<r<\varrho(\xi)\},
 \quad
 \Sigma_\beta=\{V+\varrho(\xi)\xi:\ \xi\in A_\beta\},
 \quad
 \varrho(\xi)=\frac{a}{\cos\varphi},
\]
where $\varphi\in[0,\beta/2)$ is the angle between $\xi$ and $-e_1$.
Since $a\le \varrho(\xi)<a/\cos(\beta/2)=1$, we immediately get
\begin{equation}\label{eq:sector-inclusions}
 S^{a}\subset C_\beta\subset S^1 ,
\end{equation}
see Figure~\ref{fig:cone}(b); moreover, $S^R=G\cap B_R(V)$ for $R\le a$
by \eqref{eq:ball-cap-sector}.

If $U$ is a bounded Lipschitz domain and $\Gamma$ is a relatively open
subset of $\partial U$, we denote by $W^{1,p}_\Gamma(U)$ the closure in
$W^{1,p}(U)$ of the set of \emph{admissible} functions, that is, of the
functions which are Lipschitz continuous on $\overline U$ and vanish in
$U\cap N$ for some neighborhood $N$ of $\overline\Gamma$. We set
\[
 \lambda^{DN}_p(U;\Gamma)=\inf\Bigl\{\frac{\int_U|\nabla u|^p\,dx}
 {\int_U|u|^p\,dx}:\ u\in W^{1,p}_\Gamma(U)\setminus\{0\}\Bigr\},
\]
which is the first eigenvalue of the $p$-Laplacian in $U$ with Dirichlet
condition on $\Gamma$ and Neumann condition on
$\partial U\setminus\Gamma$. We write
$\lambda^{DN}_p(C_\beta)=\lambda^{DN}_p(C_\beta;\Sigma_\beta)$ and
$\lambda^{DN}_p(S^R)=\lambda^{DN}_p(S^R;\Gamma_\beta\cap\partial B_R(V))$. It is immediate to show that
\begin{equation}\label{lem:sector-DN}
\lambda^{DN}_p(S^R)=\Lam R^{-p}.
\end{equation}

\subsection{Proofs of Theorems~\ref{thm:mu} and~\ref{thm:main}}

\begin{proof}[Proof of Theorem~\ref{thm:mu}]
e first exploit the inclusions \eqref{eq:sector-inclusions}. Let $u$ be an admissible function for $C_\beta$, vanishing in
$C_\beta\cap N$ for a neighborhood $N$ of $\overline{\Sigma_\beta}$, and
let $\bar u$ be its extension by zero to $S^1$. Since
$S^1\cap\partial C_\beta\subset\overline{\Sigma_\beta}$, the function
$\bar u$ vanishes in $S^1\cap N$, and it is therefore Lipschitz on
$\overline{S^1}$. The closed spherical cap
$\overline{\Gamma_\beta}\cap\partial B_1(V)$ meets $\overline{C_\beta}$
only along the relative boundary of $\Sigma_\beta$, where
$\varphi=\beta/2$; hence $\bar u$ vanishes in a neighborhood of this cap.
Thus $\bar u$ is an admissible function for $S^1$, with the same
Rayleigh quotient as $u$, and $\lambda^{DN}_p(S^1)\le\lambda^{DN}_p(C_\beta)$.
Similarly, if $u$ is an admissible function for $S^a$, its extension by
zero to $C_\beta$ is Lipschitz on $\overline{C_\beta}$; since
$\overline{S^a}$ meets $\overline{\Sigma_\beta}$ only at the origin, which
lies on the spherical cap of $S^a$, this extension vanishes in a
neighborhood of $\overline{\Sigma_\beta}$. Hence
$\lambda^{DN}_p(C_\beta)\le\lambda^{DN}_p(S^a)$, and the first two
inequalities in \eqref{eq:thm-mu} follow from
\eqref{eq:sector-inclusions} and \eqref{lem:sector-DN}, with $R=1$ and
$R=a$.

For the last inequality in \eqref{eq:thm-mu}, let $u$ be an admissible function for $C_\beta$ and
let $\tilde u(x,z)=u(x,z)$ if $x>0$, $\tilde u(x,z)=-u(-x,z)$ if $x<0$,
and $\tilde u(0,z)=0$. Since $u$ vanishes near $\overline{\Sigma_\beta}$,
$\tilde u$ is Lipschitz on $\overline G$. It is odd with respect to the
reflection $\rho(x,z)=(-x,z)$, which preserves $G$, so that
$\int_G|\tilde u|^{p-2}\tilde u\,dx=0$, and its Rayleigh quotient on $G$
coincides with that of $u$ on $C_\beta$. By \eqref{eq:rayleigh},
$\mu_{1,p}(G)\le\lambda^{DN}_p(C_\beta)$.

 For the lower bound on the Neumann
eigenvalue, by \eqref{eq:BCT-intro} applied to $\G_\beta^{(n)}$, by
Theorem~\ref{thm:K} and by \eqref{eq:volume-ruotato},
\begin{equation}\label{eq:rhs-limit}
 \mu_{1,p}(\G_\beta^{(n)})\ge C_{\mathrm{BCT}}(n,p)
 \frac{K_n(\G_\beta^{(n)})^p}{|\G_\beta^{(n)}|^{p/n}}
 =\frac{\Lam}{a_\beta^p}\bigl(1+o(1)\bigr).
\end{equation}
Together with \eqref{eq:thm-mu}, this gives
\[
 \frac{\Lam}{a_\beta^p}\bigl(1+o(1)\bigr)\le\mu_{1,p}(\G_\beta^{(n)})
 \le\lambda^{DN}_p(C_\beta)\le\frac{\Lam}{a_\beta^p},
\]
and since $a_\beta\to1$ both $\mu_{1,p}(\G_\beta^{(n)})$ and
$\lambda^{DN}_p(C_\beta)$ converge to $\Lam$.
\end{proof}

\begin{remark}\label{rem:two-cap}
let $u_a$ be the positive radial first Dirichlet eigenfunction of $B^n_a$. Since $S^a=G\cap B_a(V)$, the odd extension of the restriction to $S^a$
of $u_a(\cdot-V)$, extended by zero to $C_\beta$, is
\[
 \Phi(y)=u_a(y-ae_1)-u_a(y+ae_1),
\]
the first Dirichlet eigenfunction of the ball of radius $a$ centred at
one vertex minus its mirror image centred at the other vertex. Its
Rayleigh quotient on $G$ equals $\Lam a^{-p}$, and it gives directly the
upper bound $\mu_{1,p}(G)\le\Lam/\cos^p(\beta/2)$. This is exactly the
test function used in the proof of \cite[Theorem~3.1]{BNT} when
$\Omega=G$: there the caps are centred at two diametral points, which for
$G$ are the vertices, and have radius $\operatorname{diam}(G)/2=a$, while
the normalizing constant is equal to $1$ by symmetry. In \cite{BNT} the
Rayleigh quotient is estimated by an integration by parts which uses the
convexity of $\Omega$, so that the bound holds for every convex set; for
$G$ we have computed it exactly in polar coordinates.
\end{remark}

\begin{proof}[Proof of Theorem~\ref{thm:main}]
By \eqref{eq:BCT-intro}, which holds for every bounded Lipschitz domain,
the infimum in Theorem~\ref{thm:main} is at least $C_{\mathrm{BCT}}(n,p)$.
On the other hand, the double cones $\G_\beta^{(n)}$ are bounded Lipschitz
domains, and by Theorem~\ref{thm:mu} and \eqref{eq:rhs-limit}
\[
 1\le\frac{\mu_{1,p}(\G_\beta^{(n)})}
 {C_{\mathrm{BCT}}(n,p)K_n(\G_\beta^{(n)})^p|\G_\beta^{(n)}|^{-p/n}}
 \le\frac{\Lam/a_\beta^p}{(\Lam/a_\beta^p)(1+o(1))}
 \longrightarrow1
\]
as $\beta\downarrow0$. Hence the infimum equals $C_{\mathrm{BCT}}(n,p)$,
and it is approached along the double cones.
\end{proof}

\begin{remark}
In dimension two, Cianchi's formula \eqref{eq:cianchi} shows that
$K_2(\Omega_\beta)^2/|\Omega_\beta|=2$ for every $\beta$, since the area and
the minimal width of $\Omega_\beta$ both equal $\sin\beta$. The right-hand
side of \eqref{eq:BCT-intro} is then exactly $\Lambda_{2,p}$, and
\eqref{eq:BCT-intro} together with Theorem~\ref{thm:mu} yields
\[
 \Lambda_{2,p}\le\mu_{1,p}(\Omega_\beta)\le\frac{\Lambda_{2,p}}{\cos^p(\beta/2)}
\]
for every $\beta$ and every $p>1$. In the plane, therefore,
Theorem~\ref{thm:main} follows from Cianchi's formula and the two-cap
test function alone; the upper bound also follows from \eqref{eq:BNT}.
\end{remark}

\begin{remark}\label{rem:geometric}
Let $\Omega\subset\R^n$ be a bounded convex set. Combining
\eqref{eq:BCT-intro} with the upper bound \eqref{eq:BNT} proved in
\cite[Theorem~3.1]{BNT} we get
\[
 C_{\mathrm{BCT}}(n,p)\frac{K_n(\Omega)^p}{|\Omega|^{p/n}}
 \le\mu_{1,p}(\Omega)<\frac{2^p\Lam}{\operatorname{diam}(\Omega)^p},
\]
that is,
\begin{equation}\label{eq:geometric}
 K_n(\Omega)\,\operatorname{diam}(\Omega)<2^{\frac{n-1}n}\,n\,
 |\Omega|^{\frac1n},
\end{equation}
an inequality which no longer involves $p$. By Theorem~\ref{thm:K} and
\eqref{eq:volume-ruotato},
\[
 \lim_{\beta\downarrow0}\frac{K_n(\G_\beta^{(n)})\,
 \operatorname{diam}(\G_\beta^{(n)})}{|\G_\beta^{(n)}|^{1/n}}
 =2^{\frac{n-1}n}\,n,
\]
so that the constant in \eqref{eq:geometric} is sharp. For $n=2$ and centrally
symmetric sets, by Cianchi's formula \eqref{eq:cianchi} inequality
\eqref{eq:geometric} reads $w(\Omega)\operatorname{diam}(\Omega)<2|\Omega|$.
This remark is the only point of the paper where a result of \cite{BNT}
is used.
\end{remark}

\begin{remark}\label{rem:nodal-p}
For $p\ne2$ we do not know whether
$\mu_{1,p}(\G_\beta^{(n)})=\lambda^{DN}_p(C_\beta)$, that is, whether a
first eigenfunction is odd and vanishes exactly on $\Sigma_\beta$, even
for small $\beta$. Theorem~\ref{thm:mu} shows that the two eigenvalues
are asymptotically equal, and Theorem~\ref{thm:linear} shows that they
coincide for $p=2$ and small $\beta$.
\end{remark}

\section{The linear case}
\label{sec:linear}

In this section $p=2$, and we keep the notation of
Section~\ref{sec:proof-main}. Linearity is used in an essential way only in the parity decomposition below.

First, we observe that, by using the characterization of Sobolev functions by absolute continuity
on lines \cite[Theorem~2.1.4]{Ziemer}, we can easily show that
if $u\in W^{1,2}(G)$ is odd with respect to $\rho$, then
$u|_{C_\beta}\in W^{1,2}_\Sigma(C_\beta)$; if $v\in W^{1,2}_\Sigma(C_\beta)$, its odd extension belongs to
$W^{1,2}(G)$;
if $v\in W^{1,2}(C_\beta)$, its even extension belongs to
$W^{1,2}(G)$.

The reflection $\rho$ preserves $G$, and every $u\in W^{1,2}(G)$ splits as
$u=u_o+u_e$, with $u_o=(u-u\circ\rho)/2$ odd and $u_e=(u+u\circ\rho)/2$
even. Since the Neumann Laplacian is linear and commutes with $\rho$,
the odd and even parts of a Neumann eigenfunction of $G$ are Neumann
eigenfunctions with the same eigenvalue, unless they vanish; this is the
step which has no counterpart for $p\ne2$. If $u$ is an odd
eigenfunction corresponding to the eigenvalue $\mu_{1,2}(G)$, then
its restriction to $C_\beta$ belongs to $W^{1,2}_\Sigma(C_\beta)$, and
testing the weak equation on $G$ with the odd extensions of functions in
$W^{1,2}_\Sigma(C_\beta)$, which are admissible, shows that $u|_{C_\beta}$ is an
eigenfunction of the mixed problem on $C_\beta$, with eigenvalue $\mu_{1,2}(G)$.
Conversely, if $v$ is an eigenfunction of the mixed problem and
$\tilde v$ is its odd extension, then for every $\phi\in W^{1,2}(G)$ we can write
\[
 \int_G\nabla\tilde v\cdot\nabla\phi\,dx
 =\int_G\nabla\tilde v\cdot\nabla\phi_o\,dx
 =2\int_{C_\beta}\nabla v\cdot\nabla\phi_o\,dx,
\]
since $\nabla\tilde v\cdot\nabla\phi_e$ is odd. We can  similarly reason for
$\int_G\tilde v\phi$. Since $\phi_o|_{C_\beta}\in W^{1,2}_\Sigma(C_\beta)$, $\tilde v$ is a Neumann
eigenfunction of $G$. The same argument identifies the even
eigenfunctions of $G$ with the even extensions of the Neumann
eigenfunctions of $C_\beta$. Denoting by $\mu_{1,2}(C_\beta)$ the first
nonzero Neumann eigenvalue of $C_\beta$, we obtain
\begin{equation}\label{eq:parity-minimum}
 \mu_{1,2}(\G_\beta^{(n)})=\min\bigl\{\lambda_2^{DN}(C_\beta),\
 \mu_{1,2}(C_\beta)\bigr\}.
\end{equation}

Formula \eqref{eq:thm-mu} with $p=2$ gives
\begin{equation}\label{eq:odd-branch}
 j_{n/2-1,1}^2\le\lambda_2^{DN}(C_\beta)\le\frac{j_{n/2-1,1}^2}{\cos^2(\beta/2)}
\end{equation}
for every $0<\beta<\pi/2$. 

\begin{lemma}\label{lem:even-limit}
For every $n\ge2$, $\mu_{1,2}(C_\beta)\to j_{n/2,1}^2$ as
$\beta\downarrow0$.
\end{lemma}

\begin{proof}
For the reader's convenience we split the proof in steps.

\noindent \emph{Step 1: comparison with the sector $S^1$.} With
$\varrho(\xi)=a/\cos\varphi$ as in Section~\ref{sec:proof-main}, the map
\[
 \Psi_\beta(V+r\xi)=V+\varrho(\xi)\,r\xi,\qquad 0<r<1,\ \xi\in A_\beta,
\]
is a bi-Lipschitz homeomorphism of $S^1$ onto $C_\beta$. Uniformly on
$A_\beta$ we have $\varrho=1+O(\beta^2)$ and
$|\nabla_{\mathbb S^{n-1}}\varrho|=a\sin\varphi/\cos^2\varphi=O(\beta)$.
In polar coordinates centred at $V$, $\Psi_\beta$ maps $(r,\xi)$ to
$(\varrho(\xi)r,\xi)$, so its Jacobian equals $\varrho^n=1+O(\beta^2)$;
moreover, $D\Psi_\beta$ acts on radial vectors as multiplication by
$\varrho$, and on a unit tangent vector $e$ to the sphere as
$e\mapsto\varrho\,e+(\partial_e\varrho)\,\xi$, so that
$\|D\Psi_\beta-I\|=O(\beta)$. Hence, for every $v\in W^{1,2}(C_\beta)$,
the function $\tilde v=v\circ\Psi_\beta$ belongs to $W^{1,2}(S^1)$ and
\[
 \int_{C_\beta}|\nabla v|^2=(1+O(\beta))\int_{S^1}|\nabla\tilde v|^2,
 \qquad
 \int_{C_\beta}v^2=(1+O(\beta^2))\int_{S^1}\tilde v^2 .
\]
The first nonzero Neumann eigenvalue is the second eigenvalue in the
min--max principle, the minimum over two-dimensional subspaces of
$W^{1,2}$ of the maximum of the Rayleigh quotient; since
$v\mapsto v\circ\Psi_\beta$ is a linear isomorphism of
$W^{1,2}(C_\beta)$ onto $W^{1,2}(S^1)$, we obtain
\begin{equation}\label{eq:bilipschitz-comparison}
 \mu_{1,2}(C_\beta)=\bigl(1+O(\beta)\bigr)\,\mu_{1,2}(S^1).
\end{equation}

\emph{Step 2: the Neumann spectrum of $S^1$.} Let
$0=\eta_0<\eta_1(\beta)\le\eta_2(\beta)\le\dots$ be the Neumann
eigenvalues of the Laplace--Beltrami operator on the geodesic ball
$A_\beta\subset\mathbb S^{n-1}$, with an $L^2(A_\beta)$-orthonormal
basis of eigenfunctions $Y_k$. Expanding a function on $S^1$ in the
basis $\{Y_k\}$, the Neumann eigenfunctions of $S^1$ can be chosen of
the form $f(r)Y_k(\xi)$, and for such a function the Rayleigh quotient
equals
\[
 \frac{\int_0^1\bigl(|f'|^2+\eta_k r^{-2}|f|^2\bigr)r^{n-1}\,dr}
 {\int_0^1|f|^2r^{n-1}\,dr}\ \ge\ \eta_k ,
\]
since $r\le1$. The map $y\mapsto\exp_{-e_1}\bigl((\beta/2)y\bigr)$
identifies $B^{n-1}_1$ with $A_\beta$, and after division by
$(\beta/2)^2$ the pull-back of the round metric converges uniformly,
together with its volume density, to the Euclidean one; hence
$(\beta/2)^2\eta_1(\beta)$ converges to the first nonzero Neumann
eigenvalue of $B^{n-1}_1$ (for $n=2$, $\eta_1(\beta)=(\pi/\beta)^2$
exactly), and in particular $\eta_1(\beta)\to+\infty$. Therefore, for
$\beta$ small, the first nonzero eigenvalue of $S^1$ is attained by a
radial function ($k=0$), that is, by the first nonconstant solution of
\[
 -(r^{n-1}f')'=\mu\,r^{n-1}f\quad\text{in }(0,1),\qquad f'(1)=0,
\]
with $f$ bounded at $0$. The bounded solutions are
$f(r)=r^{-n/2+1}J_{n/2-1}(\sqrt\mu\,r)$, and since
$\frac{d}{dr}\bigl(r^{-n/2+1}J_{n/2-1}(kr)\bigr)=-k\,r^{-n/2+1}J_{n/2}(kr)$
\cite[\S3.2]{Watson}, the condition $f'(1)=0$ gives
$J_{n/2}(\sqrt\mu)=0$. Hence $\mu_{1,2}(S^1)=j_{n/2,1}^2$
for $\beta$ small, and \eqref{eq:bilipschitz-comparison} concludes.
\end{proof}


We can finally prove Theorem~\ref{thm:linear}.

\begin{proof}
By \eqref{eq:odd-branch},
$\lambda_2^{DN}(C_\beta)\to j_{n/2-1,1}^2$, while by
Lemma~\ref{lem:even-limit}, $\mu_{1,2}(C_\beta)\to j_{n/2,1}^2$. Since the
first positive zero $j_{\nu,1}$ is strictly increasing in $\nu\ge0$
\cite[Section~15.6]{Watson}, the two limits are strictly ordered, and
there exists $\beta_0>0$ such that
\[
 \lambda_2^{DN}(C_\beta)<\mu_{1,2}(C_\beta)
 \qquad\text{for }0<\beta<\beta_0 .
\]
For such $\beta$, \eqref{eq:parity-minimum} gives
$\mu_{1,2}(\G_\beta^{(n)})=\lambda_2^{DN}(C_\beta)$, and the two-sided bound
follows from \eqref{eq:odd-branch}. Every first eigenfunction is odd,
because its even part would be an even eigenfunction with eigenvalue
$\mu_{1,2}(\G_\beta^{(n)})<\mu_{1,2}(C_\beta)$, hence zero. Its restriction to
$C_\beta$ is a first eigenfunction of the mixed problem on the connected
domain $C_\beta$, which is simple and of constant sign. Therefore
$\mu_{1,2}(\G_\beta^{(n)})$ is simple and, up to the sign, the first
eigenfunction is positive in $C_\beta$, negative in $\rho(C_\beta)$, and
vanishes exactly on $\Sigma_\beta$. 
\end{proof}

\begin{remark}
Theorem~\ref{thm:linear} justifies, for $p=2$ and small $\beta$, the
heuristic of Figure~\ref{fig:cone} in its strongest form: the nodal set
of the first eigenfunction is the flat cut, and
$\mu_{1,2}(\G_\beta^{(n)})=\lambda_2^{DN}(C_\beta)$. Its proof uses neither
\eqref{eq:BCT-intro} nor Theorem~\ref{thm:K}, nor any result of
\cite{BNT}, and therefore gives an independent proof of
Theorem~\ref{thm:mu} for $p=2$. For $n=2$, the parity decomposition
yields directly, for thin rhombi, the identification of the nodal line
used in \cite{BCT} (see \cite{BCT09}). The only step which does not
extend to $p\ne2$ is the parity decomposition \eqref{eq:parity-minimum}:
for $p\ne2$ the comparison with the two caps still holds, but it only gives an upper bound
for $\mu_{1,p}(\G_\beta^{(n)})$, and in this paper the lower bound is
provided by \eqref{eq:BCT-intro} and Theorem~\ref{thm:K}.
\end{remark}



\begin{thebibliography}{99}

\bibitem{AFP}
L.~Ambrosio, N.~Fusco, D.~Pallara,
\emph{Functions of Bounded Variation and Free Discontinuity Problems},
Oxford Mathematical Monographs, Clarendon Press, Oxford, 2000.

\bibitem{Avinyo}
A.~Aviny\'o,
\emph{Isoperimetric constants and some lower bounds for the eigenvalues
of the $p$-Laplacian},
Nonlinear Anal. \textbf{30} (1997), no.~1, 177--180.

\bibitem{AvinyoMora}
A.~Aviny\'o, X.~Mora,
\emph{Geometric inequalities of Cheeger type for the first positive
eigenvalue of the $n$-dimensional free membrane problem},
Ital. J. Pure Appl. Math. \textbf{2} (1997), 133--140.

\bibitem{Bhattacharya} T. Bhattacharya, \emph{Radial symmetry of the first
eigenfunction for the $p$-Laplacian in the ball}, Proc. Amer. Math.
Soc. 104 (1988), no.~1, 169--174.

\bibitem{BCT09}
B.~Brandolini, F.~Chiacchio, C.~Trombetti,
\emph{Sharp estimates for eigenfunctions of a Neumann problem},
Comm. Partial Differential Equations \textbf{34} (2009), no.~10--12,
1317--1337.

\bibitem{BCT}
B.~Brandolini, F.~Chiacchio, C.~Trombetti,
\emph{Optimal lower bounds for eigenvalues of linear and nonlinear
Neumann problems},
Proc. Roy. Soc. Edinburgh Sect. A \textbf{145} (2015), no.~1, 31--45.

\bibitem{BNT}
L.~Brasco, C.~Nitsch, C.~Trombetti,
\emph{An inequality \`a la Szeg\H{o}--Weinberger for the $p$-Laplacian
on convex sets},
Commun. Contemp. Math. \textbf{18} (2016), no.~6, 1550086, 23~pp.

\bibitem{Cianchi}
A.~Cianchi,
\emph{On relative isoperimetric inequalities in the plane},
Boll. Un. Mat. Ital. B (7) \textbf{3} (1989), no.~2, 289--325.

\bibitem{KawohlFridman}
B.~Kawohl, V.~Fridman,
\emph{Isoperimetric estimates for the first eigenvalue of the
$p$-Laplace operator and the Cheeger constant},
Comment. Math. Univ. Carolin. \textbf{44} (2003), no.~4, 659--667.

\bibitem{Kuwert}
E.~Kuwert,
\emph{Note on the isoperimetric profile of a convex body},
in: \emph{Geometric Analysis and Nonlinear Partial Differential
Equations}, Springer, Berlin, 2003, 195--200.

\bibitem{Lindqvist}
P.~Lindqvist,
\emph{On the equation $\operatorname{div}(|\nabla u|^{p-2}\nabla u)
+\lambda|u|^{p-2}u=0$},
Proc. Amer. Math. Soc. \textbf{109} (1990), no.~1, 157--164.

\bibitem{Maggi}
F.~Maggi,
\emph{Sets of Finite Perimeter and Geometric Variational Problems},
Cambridge Studies in Advanced Mathematics~135, Cambridge University
Press, Cambridge, 2012.

\bibitem{M} V. G. Maz'ja, \emph{Sobolev Spaces}, Springer Series in
Soviet Mathematics, Springer-Verlag, Berlin, 1985.

\bibitem{Milman}
E.~Milman,
\emph{On the role of convexity in isoperimetry, spectral gap and
concentration},
Invent. Math. \textbf{177} (2009), no.~1, 1--43.

\bibitem{PayneWeinberger}
L.~E.~Payne, H.~F.~Weinberger,
\emph{An optimal Poincar\'e inequality for convex domains},
Arch. Rational Mech. Anal. \textbf{5} (1960), 286--292.

\bibitem{RV}
M.~Ritor\'e, E.~Vernadakis,
\emph{Isoperimetric inequalities in Euclidean convex bodies},
Trans. Amer. Math. Soc. \textbf{367} (2015), no.~7, 4983--5014.

\bibitem{Watson}
G.~N.~Watson,
\emph{A Treatise on the Theory of Bessel Functions},
2nd ed., Cambridge University Press, Cambridge, 1944.

\bibitem{Weinberger}
H.~F.~Weinberger,
\emph{An isoperimetric inequality for the $N$-dimensional free membrane
problem},
J. Rational Mech. Anal. \textbf{5} (1956), 633--636.

\bibitem{Ziemer}
W.~P.~Ziemer,
\emph{Weakly Differentiable Functions},
Graduate Texts in Mathematics~120, Springer, New York, 1989.

\end{thebibliography}
\end{document}